\documentclass[11pt,a4paper]{amsart}
\usepackage[T1]{fontenc}
\usepackage{lmodern,amssymb,microtype}
\usepackage[margin=2.55cm]{geometry}
\usepackage[hidelinks,hypertexnames=false]{hyperref}
\hypersetup{pdftitle={From Ax--Schanuel to green fields in positive characteristic}}
\numberwithin{equation}{section}
\newtheorem{theorem}{Theorem}[section]
\newtheorem{lemma}[theorem]{Lemma}
\newtheorem{proposition}[theorem]{Proposition}
\newtheorem{corollary}[theorem]{Corollary}
\newtheorem{fact}[theorem]{Fact}
\newtheorem*{baysconjecture}{Conjecture}
\newtheorem{claim}{Claim}[theorem]
\theoremstyle{definition}
\newtheorem{definition}[theorem]{Definition}
\newtheorem{question}[theorem]{Question}
\newtheorem{example}[theorem]{Example}
\theoremstyle{remark}
\newtheorem{remark}[theorem]{Remark}
\newcommand{\F}{\mathbb F_p^{\mathrm{alg}}}
\newcommand{\G}{\mathbb G_m}
\newcommand{\Z}{\mathbb Z}
\newcommand{\Q}{\mathbb Q}
\newcommand{\Zp}{\mathbb Z_p}
\newcommand{\K}{\mathcal K_p}
\newcommand{\ult}{\mathcal D}
\newcommand{\td}{\operatorname{trdeg}}
\newcommand{\rk}{\operatorname{rk}}
\newcommand{\loc}{\operatorname{loc}}
\newcommand{\andeg}{\operatorname{andeg}}
\newcommand{\mrk}{\operatorname{MR}}
\newcommand{\urk}{\operatorname{U}}
\newcommand{\acl}{\operatorname{acl}}
\newcommand{\ac}[1]{{#1}^{\mathrm{alg}}}
\DeclareMathOperator{\dlog}{dlog}
\newcommand{\dif}{\mathrm{d}}
\newcommand{\SLT}{\mathrel{\leqslant}}
\newcommand{\m}{\mathfrak m}
\newcommand{\Dd}{\Delta}
\newcommand{\Gm}[1]{\G^{#1}}
\title[From Ax--Schanuel to green fields]{From Ax--Schanuel to green fields\\in positive characteristic}
\author[P. KOWALSKI]{Piotr Kowalski$^{\diamondsuit}$}
\thanks{$^{\diamondsuit}$
 Supported by the Narodowe Centrum Nauki grant no. 2021/43/B/ST1/00405 and by the T\"{u}bitak grant no. 1001-124F359.}
\address{$^{\diamondsuit}$Instytut Matematyczny\\
Uniwersytet Wroc{\l}awski\\
Wroc{\l}aw\\
Poland}
\email{\href{mailto:pkowa@math.uni.wroc.pl}{pkowa@math.uni.wroc.pl}}
\urladdr{\url{http://www.math.uni.wroc.pl/~pkowa/}}
\date{}
\begin{document}
\begin{abstract}
We show a multiplicative Ax--Schanuel inequality in positive
characteristic using a bound on invariant differential forms. By
this inequality and an ultraproduct argument, we construct uncollapsed
green fields in every positive characteristic. For each prime $p$,
we obtain an $\omega$-stable expansion of an algebraically closed field
of characteristic $p$ by a divisible torsion-free multiplicative subgroup.
The field and the distinguished subgroup have Morley ranks
$\omega\cdot 2$ and $\omega$, respectively. We also discuss the obstructions
to collapsing this construction to finite Morley rank and their connection
with the question of whether there are infinitely many $p$-Mersenne primes.
\end{abstract}
\maketitle
\vspace{-1.8\baselineskip}

\setcounter{tocdepth}{3}
\makeatletter
\begingroup
\def\l@section{\@tocline{1}{.2\baselineskip}{0pt}{}{\bfseries}}
\def\l@subsection{\@tocline{2}{0pt}{1.8em}{5pc}{}}
\def\l@subsubsection{\@tocline{3}{0pt}{4.3em}{7pc}{}}
\tableofcontents
\endgroup
\makeatother
\newpage

\addtolength{\abovedisplayskip}{-3pt}
\addtolength{\belowdisplayskip}{-3pt}

\section{Introduction}\label{intro}

The question of the existence of bad fields arose in the study of simple
groups of finite Morley rank, in connection with the Cherlin--Zilber
Algebraicity Conjecture (see \cite{BHMW,H}). A \emph{bad field} is a field of finite Morley rank equipped
with an infinite proper definable subgroup of its multiplicative
group (see \cite[p.~915]{N}). The possibility of bad fields
already arose in Zilber's early work on the interpretation of
fields in groups of finite Morley rank
(see \cite[p.~108]{ABC}). Following Poizat, we call the elements of the
distinguished subgroup \emph{green}.

In characteristic zero, Poizat \cite{P} used Hrushovski's amalgamation
method to construct an $\omega$-stable \emph{green field} of Morley rank
$\omega\cdot 2$ with a \emph{green subgroup} of Morley rank $\omega$. A crucial ingredient was a finiteness result concerning intersections of algebraic
varieties with cosets of subtori, known as \emph{weak CIT}, which
Zilber \cite[Corollary~3]{Z} deduced from Ax's differential version
of Schanuel's conjecture. Subsequently, Baudisch,
Hils, Martin-Pizarro and Wagner \cite{BHMW} collapsed Poizat's
construction, obtaining a bad field of Morley rank $2$ with a green
subgroup of Morley rank $1$ (see \cite[Corollary~4.8]{H} for Hils's correction of a gap
noticed by Roche in \cite[Theorem~9.2]{BHMW}).

A related construction was considered by Poizat \cite{P02}.
In positive characteristic, the results of van den Dries and
G\"unayd{\i}n \cite[Corollary~6.2, Theorem~6.4, Lemma~6.6 and
Proposition~8.10]{DG} yield $\omega$-stable expansions of algebraically
closed fields by divisible torsion-free multiplicative subgroups in
which the field has Morley rank $\omega$ and the distinguished subgroup
has Morley rank~$1$. There, multiplicative independence
in the subgroup implies algebraic independence. In particular,
the equation $x+y=1$ has only finitely many solutions in the
subgroup. We shall construct green fields in which such solutions
are Zariski dense in the corresponding curve.

My interest in this problem goes back to the spring of 2005. I was
in Cambridge for the programme on model theory and its applications
to algebra and analysis at the Isaac Newton Institute. It was there
that I learnt that I would spend the academic year 2005/06 in Oxford
as a MODNET postdoc with Boris Zilber. While I was still in Cambridge,
Boris suggested that I look for versions of Ax's theorem in positive
characteristic (see \cite[p.~685]{K24}). One of the motivations was
to see how far one could carry out Poizat's construction in this
setting.

In \cite[\S2B]{K24}, I discussed a possible approach to
constructing green fields in positive characteristic via a suitable
analogue of weak CIT. However, Ax's differential theorem has no
straightforward analogue in positive characteristic, and weak CIT
fails in this setting.

In this paper, we deduce a multiplicative Ax--Schanuel inequality
from \cite[Proposition~3.2]{K} and use it to obtain the two
uniformity statements needed for the uncollapsed construction.

Poizat's construction in \cite{P} and ours use the same
\emph{predimension}. For an algebraically closed
subfield $A$ of a field $K$ and a tuple $x\in(K^\times)^n$, we put
\begin{equation}\label{predim}
 \delta_A(x):=2\td(x/A)-\ell_A(x),
\end{equation}
where
\[
 \ell_A(x):=\rk_{\Z}\langle x_1A^\times,\ldots,x_nA^\times\rangle
 \quad\text{in }K^\times/A^\times
\]
is the \emph{multiplicative rank} of $x$ modulo $A^\times$. Taking $A$ to be
the algebraic closure of the prime field, we require $\delta_A(x)\geqslant0$
for every green tuple $x$. In Poizat's torsion-free setting one also
excludes nontrivial algebraic green elements. In positive characteristic
this follows automatically from torsion-freeness.
The difficulty in expressing the nonnegativity of the
predimension in first-order logic is that the exponents
in a multiplicative relation can be arbitrarily large.

We now compare the two constructions step by step. In particular, we
explain how an ultraproduct argument in characteristic $p$ takes the
place of Zilber's weak CIT.

\subsection{Poizat's approach in characteristic zero}
\label{poizatapproach}\begin{enumerate}
\let\fullwidthdisplay\relax 
\item \emph{Ax's theorem.}
Let $L$ be a field of characteristic zero with derivations
$D_1,\ldots,D_m$ and common constant field $k=\bigcap_i\ker D_i$.
Let $x\in(L^\times)^n$ and $y\in L^n$ satisfy
\[
 D_i y_j=\frac{D_i x_j}{x_j}
\]
for all $i,j$. Then, by Ax's theorem \cite[Theorem~3]{Ax}, we have
\begin{equation*}\tag{$\mathrm{AS}_0$}\label{aszero}
 \td(x,y/k)\ \geqslant\ \rk_L(D_i x_j)_{i,j}+\ell_k(x).
\end{equation*}
Here $\ell_k(x)$ is defined as above, even if $k$ is not algebraically
closed.

\item \emph{Zilber's weak CIT.}
Zilber \cite[Corollary~3]{Z} deduced a weak form of the conjecture on
intersections with tori from Ax's theorem (see also \cite{P}).
For each algebraic family of irreducible subvarieties of $\Gm n$ there
is a finite list of proper subtori. If a member $V$ meets a coset of
a subtorus $H$ in a component of dimension greater than
$\dim V+\dim H-n$, that component lies in a translate of a subtorus on
the list.

\item \emph{The uncollapsed green field.}
Poizat \cite{P} used this finiteness to axiomatize nonnegativity of
the predimension \eqref{predim}. The Hrushovski limit of the resulting
class with strong embeddings has an $\omega$-stable theory. The field
has Morley rank $\omega\cdot2$ and the distinguished subgroup has rank
$\omega$ (see also \cite[\S3]{H} and \cite{C}).
\end{enumerate}

\subsection{Our approach in characteristic \texorpdfstring{$p>0$}{p > 0}}
\label{ourapproach}
\begin{enumerate}
\let\fullwidthdisplay\relax 
\item \emph{A multiplicative Ax--Schanuel inequality.}
We fix $k\models\mathrm{ACF}_p$ and put
\[
 S=k[[t_1,\ldots,t_m]],\qquad \m_S=(t_1,\ldots,t_m)S,\qquad
 L=\operatorname{Frac}S.
\]
The multiplicative group $1+\m_S$ of \emph{principal units} carries
a natural $\Zp$-module structure given by $p$-adic exponentiation
(see Section~\ref{multiplicative}). For $x=(x_1,\ldots,x_n)\in(1+\m_S)^n$,
we denote by $\rho(x)$ the rank of the $\Zp$-submodule of $1+\m_S$
generated by $x_1,\ldots,x_n$. By Corollary~\ref{jacbound} we have
\begin{equation*}\tag*{\eqref{as}}
 \td(x/k)\ \geqslant\ \rk_L\operatorname{Jac}(x)+\ell_k(x)-\rho(x).
\end{equation*}
Here $\operatorname{Jac}(x)=(\partial x_j/\partial t_i)_{i,j}$.
In Proposition~\ref{ax} we prove the stronger bound with the dimension
of the \emph{formal locus} of $x$ in place of the Jacobian rank.

\item \emph{Uniformity via ultraproducts.}
For tuples $x_i\in\Gm n(K_i)$ over algebraically closed subfields
$B_i\subseteq K_i$, we consider the smallest subtori $H_i$ such that
$x_i$ belongs to a translate of $H_i$ by a $B_i$-rational point.

For $a=(a_1,\ldots,a_n)\in\Z^n$, we denote by
\[
 [a]\colon\Gm n\longrightarrow\G,\qquad
 (u_1,\ldots,u_n)\longmapsto u_1^{a_1}\cdots u_n^{a_n}
\]
the corresponding \emph{character}. The characters trivial on $H_i$
form the lattice
\[
 \Lambda_i=\{a\in\Z^n:[a]|_{H_i}=1\}
          =\{a\in\Z^n:x_i^a\in B_i^\times\}.
\]
We take $p$-adic ultralimits of the vectors in chosen bases of these
lattices and apply \eqref{as} to obtain the estimate of
Proposition~\ref{transfer}. We deduce that nonnegativity of the predimension
\eqref{predim} is first-order and that finitely many matrices test
rotundity in each algebraic family (Corollaries~\ref{abs} and~\ref{rot}).

\item \emph{The uncollapsed green field.}
We require green points to be dense on rotund varieties of half the
ambient dimension. Together with the predimension condition, this
yields the strong extension property of Proposition~\ref{rich}.
We then prove $\omega$-stability and obtain the same ranks as in
characteristic zero.
\end{enumerate}

\subsection{Comparison of the two approaches}
\label{approachcomparison}
We have written \eqref{aszero} and \eqref{as} in terms of the same
multiplicative coordinates $x$. To obtain \eqref{aszero}, we apply
Ax's theorem to a maximal multiplicatively independent subtuple of $x$
modulo $k^\times$ and the corresponding coordinates of $y$. This
replaces $n$ by $\ell_k(x)$. By logarithmic differentiation, the omitted
columns of $(D_i y_j)$ are rational linear combinations of the retained
ones. Scaling column $j$ by $x_j$ gives $(D_i x_j)$ without changing
the rank.

By additivity of transcendence degree, we can put the two bounds in
the following form, with the notation of the respective cases.
\[
\begin{aligned}
 \td(x/k)&\geqslant \rk_L(D_i x_j)_{i,j}+\ell_k(x)-\td(y/k(x))
     &&\text{in characteristic zero},\\
 \td(x/k)&\geqslant \rk_L\operatorname{Jac}(x)+\ell_k(x)-\rho(x)
     &&\text{in characteristic }p.
\end{aligned}
\]
In the first inequality we subtract the transcendence degree of the
logarithms $y$ over $k(x)$. In the second we subtract the $\Zp$-rank
of the module generated by $x$ under $p$-adic exponentiation.
In particular, the second inequality involves no choice of logarithms.

The two constructions differ in the second step. In characteristic zero
weak CIT provides a finite list of subtori for all atypical intersections
in a family. In characteristic $p$ such a list may fail to exist even for
a single surface. Relations with varying exponents can disappear in an
ultraproduct, increasing the multiplicative rank. We use \eqref{as} to
show that the accompanying increase in transcendence degree suffices to
prevent a drop in the predimension of green tuples
(Corollary~\ref{abs}).

We illustrate the difference with an example of Bays and Zilber
\cite[Note~2.4]{BHMW}. Over an algebraically closed field $k$ of
characteristic $p$ we put $C=\{(x,y)\in\Gm 2:x+y=1\}$ and $V=C\times C$.
For $q=p^j$, the graph $H_q$ of the $q$th power map on $\Gm 2$ is a
two-dimensional subtorus of $\Gm 4$. Its intersection with $V$ is the curve
\[
 X_q=\{(t,1-t,t^q,(1-t)^q):t\ne 0,1\}.
\]
The expected dimension of the intersection $V\cap H_q$ in $\Gm 4$ is
\[
 \dim V+\dim H_q-\dim\Gm 4=2+2-4=0.
\]
However, $\dim(V\cap H_q)=1$. A character with exponent vector
$(a,b,c,d)$ restricts to $t^{a+qc}(1-t)^{b+qd}$ on $X_q$.
By the orders at $0$ and $1$, it is constant precisely when
\[
             a+qc=b+qd=0.
\]
For a fixed nonzero vector this happens for at most one $q$.
Every proper subtorus lies in the kernel of a nontrivial character.
Hence no finite list of proper subtori can account for all the $X_q$,
even up to translation. We return to this example when we discuss Bays's
weak $\mathrm{CIT}_p$ in Subsection~\ref{bays}.

We now compute \eqref{predim} for the generic points of these curves.
A generic point of $X_q$ over $k$ has transcendence degree $1$ and
multiplicative rank $2$ modulo $k^\times$. The ultraproduct of these
points along any nonprincipal ultrafilter on the indices $j$ is generic
on $V$ over the diagonal copy of $k$. Indeed, if $0\ne f\in k[X,Y]$,
then $f(X,X^q)\ne 0$ for $q>\deg_X f$, since distinct monomials give
distinct powers of $X$. The transcendence degree has risen to $2$ and
the multiplicative rank to $4$. The predimension is therefore zero both before and after passage to the
ultraproduct, even though no fixed nontrivial character accounts for
infinitely many of the atypical intersections.

\subsection{The main theorem}
\label{mainstatement}
We fix a prime $p$ and work in the language of rings with a unary
predicate $U$ for the green subgroup. We write $F^{\mathrm{alg}}$ for the field-theoretic
algebraic closure of $F$. In \eqref{predim} we omit the subscript when
$A=\F$. For an auxiliary tuple $a$ we also put
\[
 \Dd_A(x;a):=2\td(x,a/A)-\ell_A(x),
 \qquad \Dd_A(x;\varnothing)=\delta_A(x).
\]
We use the same convention on subscripts for $\Dd_A$.

We denote by $\K$ the class of pairs $(K,U)$ such that
$K\models\mathrm{ACF}_p$, the subgroup $U\leqslant K^\times$ is divisible
and torsion-free, and $\delta(x)\geqslant0$ for every finite tuple $x$
from $U$ (see Definition~\ref{kpdef}). We write $\operatorname{Th}(\K)$ for the set of sentences true
in every member of $\K$.

For a matrix $M$ with rows $m_1,\ldots,m_r\in\Z^n$, we define the
\emph{monomial map} $[M]\colon\Gm n\to\Gm r$ by
$[M]u=(u^{m_1},\ldots,u^{m_r})$. An irreducible subvariety
$V\subseteq\Gm n$ is \emph{rotund} if
$2\dim\overline{[M]V}\geqslant\rk M$ for every such $M$.
In the following condition, $V$ may be defined over arbitrary parameters from $K$.
\begin{equation*}\tag{EC}\label{ec}
 U^n\cap V\text{ is Zariski dense in }V
 \quad\text{for every rotund }V\subseteq\Gm n
 \text{ with }2\dim V=n.
\end{equation*}

\begin{theorem}[Main Theorem]\label{main}
The following hold.
\begin{enumerate}
\item The class $\K$ is elementary.
\item The condition \eqref{ec} is expressible by a first-order axiom
scheme over $\K$.
\item The theory
\[
 T_p=\operatorname{Th}(\K)\cup\mathrm{(EC)}
\]
(see Definition~\ref{tpdef}) is consistent, complete and $\omega$-stable. Moreover, for every
$(K,U)\models T_p$ we have
\[
 \mrk(K)=\omega\cdot2,\qquad \mrk(U)=\omega.
\]
\end{enumerate}
\end{theorem}

A natural question is whether one can now collapse our construction,
as Baudisch, Hils, Martin-Pizarro and Wagner \cite{BHMW} did in
characteristic zero. However, there is a well-known arithmetic
obstruction. Wagner \cite{Wa} proved that the existence of a bad field
of characteristic $p$ would imply that only finitely many numbers of
the form
\[
 \frac{p^n-1}{p-1}
\]
are prime. For $p=2$, these are the Mersenne primes, whose infinitude
is widely conjectured \cite{Po}. Moreover, a result of Hrushovski and
Wagner \cite{HW} implies that no collapse can preserve the
torsion-freeness of the green subgroup. We discuss these issues in
Subsection~\ref{collapse}.

Much of the model-theoretic part of the construction follows the
characteristic zero arguments of Poizat \cite{P} and their subsequent
developments, in particular \cite{BHMW,H,C}. We include the relevant
arguments to make the proof self-contained and to explain how they
apply in positive characteristic. The main difficulty is to replace
the geometric consequences of weak CIT. Our approach also yields a
direct construction of free green elements and a direct argument for
the upper bounds on Morley ranks.

This paper is organised as follows. In Section~\ref{multiplicative},
we prove a multiplicative Ax--Schanuel inequality in positive
characteristic. In Section~\ref{ultraproducts}, we use this inequality
and an ultraproduct argument to establish the two uniformity results
needed for the construction of green fields. We also obtain a
uniform bound on the predimension on a dense open subset, which
will be used in the computation of Morley ranks.
In Section~\ref{strongsection}, we study strong extensions and
establish the amalgamation and extension properties. In
Section~\ref{typesandranks}, we prove $\omega$-stability, compute
the Morley ranks and complete the proof of Theorem~\ref{main}.

In Section~\ref{future}, we announce a generalisation of Ax's formal
intersection theorem to arbitrary characteristic and discuss further
applications to Drinfeld modules and unlikely intersections. We also
discuss the relationship between Proposition~\ref{transfer} and
Bays's weak $\mathrm{CIT}_p$ and formulate several open questions.
The proof of Theorem~\ref{main}
is independent of the results announced in Section~\ref{future}.

\subsection*{Acknowledgment of AI assistance}

The problem addressed in this paper has motivated much of my
research over the last twenty years. In particular, my work on
Ax--Schanuel inequalities in positive characteristic was partly
motivated by the application to green fields obtained here.

The breakthrough came with the assistance of ChatGPT
(GPT-6.3 Astra), which, using my earlier results from \cite{K},
in particular Proposition~3.2, found several crucial steps in
the proof of the main theorem. I subsequently used ChatGPT
extensively in developing and checking the arguments and in
preparing the manuscript.

I take full responsibility for the mathematical content of this
paper, including any errors or omissions.

\addtolength{\abovedisplayskip}{5pt}
\addtolength{\belowdisplayskip}{5pt}

\section{A multiplicative Ax--Schanuel inequality}\label{multiplicative}

We fix an algebraically closed field $k$ of characteristic $p>0$ and put
\[
 S=k[[t_1,\ldots,t_m]],\qquad \m_S=(t_1,\ldots,t_m)S,\qquad
 L=\operatorname{Frac}S.
\]
The multiplicative group $1+\m_S$ of principal units carries a natural
$\Zp$-module structure. For $u\in 1+\m_S$ and
$\alpha=\sum_{i=0}^{\infty}a_i p^i\in\Zp$, where $0\leqslant a_i<p$,
we define
\[
 u^\alpha:=\prod_{i=0}^{\infty}\bigl(1+(u-1)^{p^i}\bigr)^{a_i}.
\]
Since $u^{p^i}=1+(u-1)^{p^i}$, the product converges in the $\m_S$-adic
topology and $u^\alpha=\lim_{j\to\infty}u^{n_j}$ for any sequence of
integers $n_j$ converging to $\alpha$ in $\Zp$. The module laws follow
by continuity from the laws of integer powers. This module is torsion-free
since multiplication by $p$ is injective and every nonzero element of
$\Zp$ is a power of $p$ times a unit.

For a tuple $x=(x_1,\ldots,x_n)\in(1+\m_S)^n$ we recall the notation
of Section~\ref{intro} and introduce a second rank.
\[
\begin{aligned}
 \ell_k(x)&:=\rk_{\Z}\langle x_1 k^\times,\ldots,x_n k^\times\rangle_{\Z}
      &&\text{in } L^\times/k^\times,\\
 \rho(x)&:=\rk_{\Zp}\langle x_1,\ldots,x_n\rangle_{\Zp}
      &&\text{in } 1+\m_S.
\end{aligned}
\]
Every monomial in $x$ belonging to $k^\times$ equals $1$, since its
constant term is $1$. Every integral relation on $x$ is also a
$\Zp$-relation. Thus
\[
 \rho(x)\leqslant\ell_k(x)\leqslant n.
\]
For example, if $u=1+t_1$ and $\alpha\in\Zp\setminus\Q$, then
\[
 \ell_k(u,u^\alpha)=2,\qquad \rho(u,u^\alpha)=1.
\]
In fact, $u^a(u^\alpha)^b=1$ for $a,b\in\Z$ implies $a+b\alpha=0$
by torsion-freeness, so $a=b=0$.

We recall the notion of \emph{saturation} of a subgroup (see
\cite[Chapter~II, \S2, no.~4, Proposition~10(ii) and the subsequent
definition]{Bou}). For a subgroup $B$ of an abelian group $G$ written
multiplicatively, we put
\[
 \operatorname{Sat}_G(B)
 :=\{g\in G:g^N\in B\text{ for some integer }N\geqslant1\}.
\]
This is the smallest subgroup $B'$ of $G$ containing $B$ such that
$G/B'$ is torsion-free. We say that $B$ is \emph{saturated in $G$}
if $\operatorname{Sat}_G(B)=B$.

The following lemma is a consequence of a stronger result of May
\cite[Proposition~1]{May} (see also \cite[Fact~4.5]{BZ}), who showed
that $K^\times/k^\times$ is free abelian whenever $K/k$ is a finitely
generated regular field extension. Related questions concerning the
rational ranks of such quotients for arbitrary field extensions were
considered in \cite[Theorem~A.3]{BK}. We give an elementary proof of the
statement needed here. The lemma holds in arbitrary characteristic.
In fact, for a finitely generated extension $K/k$, it suffices to
assume that $k$ is relatively algebraically closed in $K$.

\begin{lemma}\label{satlemma}
If $K$ is a finitely generated field extension of $k$, then every finitely
generated subgroup $B$ of $K^\times/k^\times$ has finite index in its
saturation $B'=\operatorname{Sat}_{K^\times/k^\times}(B)$. In particular, both $B$ and $B'$ are free abelian groups
of the same finite rank.
\end{lemma}
\begin{proof}
We put $G=K^\times/k^\times$. Since $k$ is relatively algebraically
closed in $K$, the group $G$ is torsion-free. We first show that
homomorphisms $G\to\Z$ separate points. Given
$f\in K^\times\setminus k^\times$, we extend $f$ to a transcendence
basis $f,t_2,\ldots,t_e$ of $K/k$ and put
$E=k(t_2,\ldots,t_e)(f)$. The extension $K/E$ is finite. The composite
\[
 K^\times\xrightarrow{\,N_{K/E}\,}E^\times
       \xrightarrow{\,\operatorname{ord}_{f=0}\,}\Z
\]
vanishes on $k^\times$ and sends $f$ to $[K:E]$. Here the second map
takes the order of vanishing at zero of a rational function in $f$.

Let $B\subseteq G$ be finitely generated of rank $r$. As long as the
common kernel in $B$ of the homomorphisms already chosen is nonzero,
we choose a homomorphism $G\to\Z$ nonzero on this kernel. Each step
lowers its rank by one. After $r$ steps we obtain a homomorphism
$\chi:G\to\Z^r$ which is injective on $B$. If
$g\in\operatorname{Sat}_G(B)$ and $\chi(g)=0$, we have $g^N\in B$
for some $N\geqslant1$, so $g^N=1$ and hence $g=1$. Thus
\[
 [\operatorname{Sat}_G(B):B]
 =[\chi(\operatorname{Sat}_G(B)):\chi(B)]
 \leqslant[\Z^r:\chi(B)]<\infty,
\]
since $\chi(B)$ has rank $r$.
It follows that $B'$ is finitely generated. Both groups are torsion-free
and hence free abelian. Since $B'/B$ is finite, the inclusion induces an
isomorphism
\[
 B\otimes_{\Z}\Q\xrightarrow{\ \sim\ }B'\otimes_{\Z}\Q,
\]
so their ranks are equal.
\end{proof}

For a tuple $x=(x_1,\ldots,x_n)$ of principal units we put
\[
 R_x:=k[[x_1-1,\ldots,x_n-1]],\qquad
 \andeg_k(x):=\dim R_x.
\]
Here $R_x$ denotes the image of the $k$-algebra homomorphism
\[
 k[[T_1,\ldots,T_n]]\longrightarrow S,\qquad T_i\longmapsto x_i-1,
\]
and $\dim$ denotes Krull dimension. Thus $\andeg_k(x)$ is the dimension
of the formal locus of $x$ at the identity of $\Gm n$ (see
\cite[Definition~4.3]{K}).

We deduce the following inequality from the bound on invariant
differential forms in \cite[Proposition~3.2]{K}. The point is to apply
that bound to all the $p$-adic relations at once. We first pass to a
basis of a saturated subgroup so that these relations give the required
number of independent logarithmic differentials.

\begin{proposition}\label{ax}
For every tuple $x$ of principal units in $S$ we have
\begin{equation}\label{asformal}
 \td(x/k)\ \geqslant\ \andeg_k(x)+\ell_k(x)-\rho(x).
\end{equation}
\end{proposition}
\begin{proof}
We first replace $x$ by a tuple $y$ of principal units such that the
classes of its entries form a basis of a saturated subgroup of
$k(y)^\times/k^\times$. We shall see that this replacement preserves
all four quantities occurring in \eqref{asformal}.

We put $K:=k(x)$, $\ell:=\ell_k(x)$ and $z:=\td(x/k)$.
We denote by $B$ the subgroup of $K^\times/k^\times$ generated by
the classes of the $x_i$ and put
\[
 B':=\operatorname{Sat}_{K^\times/k^\times}(B).
\]
By Lemma~\ref{satlemma}, $B'$ is free abelian of rank $\ell$.
We choose $y_1,\ldots,y_\ell\in K^\times$ whose classes form a basis of $B'$.

For $N=[B':B]$, each $y_i^N$ is a monomial in $x$ times a constant,
so $y_i^N\in S^\times$. Both $y_i$ and $y_i^{-1}$ are integral over $S$.
Since $S$ is integrally closed in $L$, we have $y_i\in S^\times$.
Dividing each $y_i$ by its constant term, which does not change its
class modulo $k^\times$, we may assume that $y_i\in1+\m_S$.
Then each $x_i$ is a monomial in $y$ and each $y_i^N$ is a monomial in $x$,
since all constant terms are $1$. Thus
\[
 N\langle y_1,\ldots,y_\ell\rangle_{\Zp}
 \subseteq\langle x_1,\ldots,x_n\rangle_{\Zp}
 \subseteq\langle y_1,\ldots,y_\ell\rangle_{\Zp}.
\]
Tensoring with $\Q_p$ gives $\rho(y)=\rho(x)$.

We also have $k(y)=K$ and $R_x\subseteq R_y$. We write
$N=p^e N'$ with $p\nmid N'$. Since $y_i^N\in R_x$ has constant term
$1$, it has a unique $N'$th root with constant term $1$ in the
complete local ring $R_x$, by Hensel's lemma. By uniqueness in $S$,
this root is $y_i^{p^e}$. Raising a power series in the $y_i-1$ to
the $p^e$th power therefore gives
\[
 R_y^{p^e}\subseteq R_x\subseteq R_y.
\]
Thus $R_y$ is integral over $R_x$, so $\andeg_k(y)=\andeg_k(x)$.
We have therefore obtained
\[
\begin{aligned}
 k(y)&=k(x), & \ell_k(y)&=\ell_k(x),\\
 \andeg_k(y)&=\andeg_k(x), & \rho(y)&=\rho(x).
\end{aligned}
\]
Replacing $x$ by $y$ and writing $n$ for the length of the new tuple,
we may therefore assume that the classes of $x_1,\ldots,x_n$ form
a basis of the saturated subgroup $B'$ of $K^\times/k^\times$.
In particular, $\ell=n$.

For a field extension $E/k$ and $f\in E^\times$, we write
\[
 \dlog_{E/k}(f):=\frac{\dif_{E/k}f}{f}\in\Omega^1_{E/k}.
\]

\begin{claim}\label{cl:log}
The forms $\dlog_{K/k}(x_1),\ldots,\dlog_{K/k}(x_n)$ in
$\Omega^1_{K/k}$ are linearly independent over $k$.
\end{claim}
\begin{proof}[Proof of Claim~\ref{cl:log}]
We first prove independence over $\mathbb F_p$. Suppose that
$\sum_i a_i\dlog_{K/k}(x_i)=0$ for integers $0\leqslant a_i<p$.
Then $\dlog_{K/k}(x^a)=0$, so $x^a\in K^p$, since
$\ker\dif_{K/k}=K^p$. The class of a $p$th root of $x^a$
in $K$ lies in $B'$ by saturation. Since the classes of the $x_i$
form a basis of $B'$, every $a_i$ is divisible by $p$ and hence zero.

Since $k$ is perfect, $K=K^p(x_1,\ldots,x_n)$. A maximal
$p$-independent subtuple of $x$ is therefore a $p$-basis of $K$
and has length $z$. After reindexing, we may assume that
$x_1,\ldots,x_z$ form such a basis. We denote the corresponding partial
derivatives by $D_1,\ldots,D_z$. For each $D\in\{D_1,\ldots,D_z\}$
and every $f\in K^\times$ we have
\begin{equation}\label{logidentity}
 D^{p-1}\left(\frac{Df}{f}\right)=-\left(\frac{Df}{f}\right)^p.
\end{equation}
To see this, we denote the basis element corresponding to $D$ by $t$
and write $f=P(t)$ for some $P\in(\ker D)[T]$ of degree less than $p$.
Over a splitting field of $P$ we have
\[
 \frac{P'(T)}{P(T)}=\sum_\alpha\frac{m_\alpha}{T-\alpha},
\]
where $m_\alpha$ is the multiplicity of the root $\alpha$. Since
$(p-1)!=-1$ and $m_\alpha^p=m_\alpha$ in $k$,
\[
 \left(\frac{\dif}{\dif T}\right)^{p-1}\frac{P'(T)}{P(T)}
 =-\left(\frac{P'(T)}{P(T)}\right)^p.
\]
Evaluation at $t$ gives \eqref{logidentity}.

Suppose now that there is a nontrivial relation
$\sum_i c_i\dlog_{K/k}(x_i)=0$ with coefficients in $k$. We choose one with
the fewest nonzero coefficients and rescale it so that $c_j=1$ for
some $j$. For each $D$ as above we have
\[
 \sum_i c_i\frac{Dx_i}{x_i}=0.
\]
Applying $D^{p-1}$ and using \eqref{logidentity}, we obtain
$\sum_i c_i(Dx_i/x_i)^p=0$. Taking $p$th roots and varying $D$
over the partial derivatives of our $p$-basis gives
\[
 \sum_i c_i^{1/p}\dlog_{K/k}(x_i)=0.
\]
Subtracting the two relations eliminates the $j$th coefficient.
By minimality, $c_i=c_i^{1/p}$ for every $i$, so all $c_i$ belong
to $\mathbb F_p$. This contradicts the $\mathbb F_p$-linear independence
proved above.
\end{proof}

We now consider the module of $\Zp$-relations on $x$, namely
\[
 \Lambda:=\left\{\lambda\in\Zp^n:
 x^\lambda=\prod_{i=1}^n x_i^{\lambda_i}=1\right\}.
\]
It is the kernel of the homomorphism
$\Zp^n\to 1+\m_S$ given by $\lambda\mapsto x^\lambda$.
The image of this map is a finitely generated torsion-free $\Zp$-module, hence
free of rank $\rho(x)$. Thus $\Lambda$ is a direct summand of
$\Zp^n$ of rank $r=n-\rho(x)$. We choose a basis
$\lambda_1,\ldots,\lambda_r$ of $\Lambda$. Since it extends to a basis
of $\Zp^n$, the reductions $\overline\lambda_1,\ldots,
\overline\lambda_r$ modulo $p$ are linearly independent over $\mathbb F_p$.

We put $V=\loc(x/k)\subseteq\Gm n$ and denote by $\widehat V$
its completion at the identity. The substitution $X_i\mapsto x_i$,
where the $X_i$ are the torus coordinates, induces a surjection
$\widehat{\mathcal O}_{V,1}\to R_x$. Its kernel is prime and
contracts to zero in $\mathcal O_{V,1}$ by the definition of $V$.
Hence the formal locus $\mathcal W=\operatorname{Spf}R_x$ is Zariski
dense in $V$ and is absolutely irreducible since $k$ is algebraically
closed. We have
\[
 \dim V=z,\qquad \dim\mathcal W=\andeg_k(x).
\]
If $r=0$, the assertion follows from $\mathcal W\subseteq\widehat V$.
Otherwise we put $A=\Gm r$ and consider the formal map
\[
 \mathcal F\colon\widehat V\longrightarrow\widehat A,\qquad
 X\longmapsto(X^{\lambda_1},\ldots,X^{\lambda_r}).
\]
Its restriction to $\mathcal W$ is the constant map to the identity
since $x^{\lambda_s}=1$ for each $s$.

For each $j\geqslant0$ we choose $a_{s,j}\in\Z^n$ congruent to
$\lambda_s$ modulo $p^{j+1}$. The maps
$X\mapsto(X^{a_{1,j}},\ldots,X^{a_{r,j}})$ on $V$ form an
$A$-compatible sequence, since each quotient
$X^{a_{s,j+1}}/X^{a_{s,j}}$ is a $p^{j+1}$th power of a monomial.
Thus $\mathcal F$ is an $A$-limit map in the sense of
\cite[Definition~2.37 and Example~2.39(2)]{K}.

We write $Z_1,\ldots,Z_r$ for the coordinates on $A$. By
\cite[Proposition~2.40]{K}, we may compute the pullback of each
invariant differential form using any term of the approximating
sequence. Passing to the function field $k(V)=K$, we obtain
\[
 \mathcal F_K^*\left(\frac{\dif Z_s}{Z_s}\right)
 =\dlog_{K/k}(x^{a_{s,0}})
 =\sum_{i=1}^n\overline{\lambda}_{s,i}\,\dlog_{K/k}(x_i).
\]
The rows $\overline\lambda_s$ are linearly independent over $k$,
since they are linearly independent over $\mathbb F_p$.
By Claim~\ref{cl:log} these $r$ pullbacks are therefore linearly
independent over $k$. Since \cite[Proposition~3.2]{K} bounds the dimension of the
image over the constant field $k$, we obtain
\[
\begin{aligned}
 \ell_k(x)-\rho(x)
 &=r=\dim_k\mathcal F_K^*(\Omega_A^{\mathrm{inv}})\\
 &\leqslant\dim V-\dim\mathcal W\\
 &=\td(x/k)-\andeg_k(x).
\end{aligned}
\]
This proves \eqref{asformal}.
\end{proof}

\addtolength{\abovedisplayskip}{-4pt}
\addtolength{\belowdisplayskip}{-4pt}
We now obtain the form of the inequality used in Section~\ref{ultraproducts}.

\begin{corollary}\label{jacbound}
For every tuple $x$ of principal units in $S$ we have
\begin{equation*}\tag{$\mathrm{AS}_p$}\label{as}
 \td(x/k)\ \geqslant\ \rk_L\operatorname{Jac}(x)+\ell_k(x)-\rho(x).
\end{equation*}
\end{corollary}
\begin{proof}
We recall that
\[
 R_x=k[[x_1-1,\ldots,x_n-1]]\subseteq S,\qquad
 \andeg_k(x)=\dim R_x,
\]
and put $E=\operatorname{Frac}R_x$. The partial derivatives
$\partial_i=\partial/\partial t_i$ on $L$ restrict to $k$-derivations
$E\to L$. Their values need not belong to $E$. By the universal
property of K\"ahler differentials and extension of scalars, we obtain
an $L$-linear map
\[
 \Phi\colon L\otimes_E\Omega^1_{E/k}\longrightarrow L^m,\qquad
 1\otimes\dif_{E/k}f\longmapsto(\partial_i f)_{1\leqslant i\leqslant m}.
\]
The $j$th column of $\operatorname{Jac}(x)$ is
$\Phi(1\otimes\dif_{E/k}x_j)$. Since $R_x$ is a complete Noetherian
local domain with residue field $k$, we have
$\dim_E\Omega^1_{E/k}=\dim R_x$ by \cite[Lemma~2.7(2)]{K}. Thus
\[
 \rk_L\operatorname{Jac}(x)
 \leqslant\dim_L\operatorname{im}\Phi
 \leqslant\dim_E\Omega^1_{E/k}
 =\andeg_k(x).
\]
The assertion follows from Proposition~\ref{ax}.
\end{proof}

The bound in Proposition~\ref{ax} can be strictly stronger than the one
in Corollary~\ref{jacbound}. Indeed, for $x=1+t_1^p$ we have
\[
 \andeg_k(x)=1,\qquad \rk_L\operatorname{Jac}(x)=0.
\]

\subsection*{Further remarks and applications}
The remainder of this section is not needed for the proof of
Theorem~\ref{main}. We first compare our argument with
those in \cite{K12} and \cite{K}. We then give an application to
raising to $p$-adic powers and conclude with an example illustrating
the role of saturation in the proof of Proposition~\ref{ax}.

\begin{remark}\label{additive}
We explain why the proof of Proposition~\ref{ax} does not require the
integrability hypothesis of \cite[Theorem~3.7]{K}.
\begin{enumerate}
\let\fullwidthdisplay\relax
\item \emph{The additive and multiplicative cases.}
The proof of \cite[Theorem~1.1]{K12} for additive power series uses
\cite[Proposition~2.5]{K12}, which was generalized in
\cite[Proposition~3.2]{K}. Over $\mathbb F_p$ the rings of algebraic
and formal endomorphisms of $\mathbb G_a$ are
\[
 \mathbb F_p[\mathrm{Fr}]\quad\text{and}\quad\mathbb F_p[[\mathrm{Fr}]],
\]
respectively, where $\mathrm{Fr}$ denotes Frobenius. For $\G$ the
corresponding rings are $\Z$ and $\Zp$.

\item\label{additive:descent} \emph{Compatibility and descent.}
In the proof of Proposition~\ref{ax}, after the reduction to a saturated
subgroup, the elements $b_j=x^{a_{s,j}}$ for fixed $s$ satisfy
\[
 b_{j+1}/b_j\in(K^\times)^{p^{j+1}},\qquad
 b_j\in(L^\times)^{p^{j+1}}.
\]
The second inclusion follows from $x^{\lambda_s}=1$. These are the
multiplicative analogues of compatibility and vanishing in
\cite[Definitions~2.2 and~2.3]{K12}. In the notation $K\subseteq L$
of our proof, the argument of \cite[Proposition~2.5]{K12} passes to
\[
 K\cap L^{p^j}\subseteq L^{p^j}\qquad(j\geqslant0)
\]
to descend linear dependence to $k=\bigcap_j L^{p^j}$.
The proof of \cite[Proposition~3.2]{K} uses the corresponding
intersections of local rings.

\item\label{additive:integrability} \emph{Integrability.}
In the proof of \cite[Theorem~3.7]{K},
integrability is used to lift scalars acting on invariant forms to
formal endomorphisms. For $\G$ the map
\[
 \operatorname{End}(\widehat{\G})=\Zp
 \longrightarrow\operatorname{End}_k(\Omega_{\G}^{\mathrm{inv}})=k,
 \qquad \alpha\longmapsto\overline\alpha
\]
has image $\mathbb F_p$. In particular, this map is not surjective.
However, \cite[Proposition~3.2]{K} requires no integrability assumption
on $A$, and the proof of Claim~\ref{cl:log} explains why coefficients
in $\mathbb F_p$ suffice for linear dependences among logarithmic
differentials.
\end{enumerate}
\end{remark}

We apply Proposition~\ref{ax} to a common $p$-adic power
\[
 x^\alpha=(x_1^\alpha,\ldots,x_n^\alpha).
\]
This gives a direct proof of the multiplicative case of
\cite[Theorem~3.4]{K24} for the ring $S$ (see also
\cite[Example~4.15(3) and Theorem~4.16]{K}). As explained in
Remark~\ref{additive}(\ref{additive:integrability}), our argument avoids
the integrability hypothesis used in the proof of
\cite[Theorem~4.16]{K}.

\begin{corollary}\label{powers}
If $\alpha\in\Zp$ satisfies $[\Q(\alpha):\Q]>n$ and
$x_1,\ldots,x_n\in1+\m_S$ are multiplicatively independent, then
\[
 \td(x,x^\alpha/k)\geqslant n+\andeg_k(x).
\]
\end{corollary}
\begin{proof}
We put $u=(x,x^\alpha)$ and $s=2n-\ell_k(u)$. We choose
$A,B\in\mathrm{Mat}_{s\times n}(\Z)$ so that the rows of $(A\ B)$
form a basis of the lattice of integral multiplicative relations
on $u$. Since $x_1,\ldots,x_n$ are multiplicatively independent, the
projection to the last $n$ coordinates is injective on this lattice.
Thus $\rk B=s\leqslant n$.

For $s>0$, we choose a set $J$ of $s$ columns with $\det B_J\ne0$.
Then $\det(A_J+TB_J)\in\Z[T]$ has degree $s$, so it does not vanish
at $\alpha$. Hence $\rk_{\Q_p}(A+\alpha B)=s$, which also holds for
$s=0$. The rows of $A+\alpha B$ are $\Zp$-relations on $x$, whence
$s\leqslant n-\rho(x)$. Since $\rho(u)=\rho(x)$, we obtain
\[
 \ell_k(u)-\rho(u)=2n-s-\rho(x)\geqslant n.
\]
Since $x_i^\alpha-1$ is a power series in $x_i-1$ with zero constant
term, we have $R_u=R_x$. Applying \eqref{asformal} to $u$ gives
the assertion.
\end{proof}

In one variable we recover \cite[Theorem~3.2]{K24}. Let $C$ be any
field of characteristic $p$ and let $x_1,\ldots,x_n\in1+XC[[X]]$
be multiplicatively independent, with $n\geqslant1$. Over $k=\ac C$
we have $\andeg_k(x)=1$, since $k[[X]]$ is finite over
$k[[x_1-1]]$ and hence also over $R_x$. For $\alpha$ as in
Corollary~\ref{powers}, the algebraicity of $k/C$ gives
\[
 \td(x,x^\alpha/C)=\td(x,x^\alpha/k)\geqslant n+1,
 \qquad\text{hence}\qquad
 \td(x,x^\alpha/C(X))\geqslant n.
\]

\begin{example}\label{satuse}
We illustrate why we pass to the saturation in Proposition~\ref{ax}.
Let $u=1+t_1$, $v=u^\alpha$ with $\alpha\in\Zp\setminus\Q$, and
$w=1+c(v-1)$ with $c\in k\setminus\{0,1\}$. We put
\[
 x=(u,v^p,w),\qquad K=k(x)=k(u,v).
\]
By Corollary~\ref{powers} for $n=1$, the elements $u,v$ are
algebraically independent over $k$. The three polynomials $u,v,w$
are pairwise nonassociate irreducibles in $k[u,v]$, so the entries
of $x$ are multiplicatively independent. The relation
$(-p\alpha,1,0)$ on $x$ is nonzero modulo $p$, yet the corresponding
form in $\Omega^1_{K/k}$ is $\dlog_{K/k}(v^p)=0$.

The classes of $u,v,w$ form a basis of the saturation, as one sees
by unique factorization in $k[u,v]$. In these coordinates the
relation is $p(-\alpha,1,0)$. Dividing by $p$ gives a relation
$(-\alpha,1,0)$ whose associated form is nonzero, namely
\[
 \dlog_{K/k}(v)-\overline\alpha\,\dlog_{K/k}(u).
\]
\end{example}

\addtolength{\abovedisplayskip}{2pt}
\addtolength{\belowdisplayskip}{2pt}
\section{An ultraproduct estimate}\label{ultraproducts}

The aim of this section is to establish the uniformity results needed
for the construction of green fields. In characteristic zero, these
results follow from Zilber's weak CIT. In positive characteristic, we
obtain them by combining \eqref{as} with an ultraproduct argument.
Proposition~\ref{transfer} is the only place in the proof of
Theorem~\ref{main} where we use Corollary~\ref{jacbound}.
All three corollaries in this section are direct consequences of
Proposition~\ref{transfer}.

The main difficulty is that multiplicative relations may disappear
when passing to an ultraproduct, as illustrated by the example in
Section~\ref{intro}. We show that the resulting increase in
multiplicative rank is compensated for by an increase in transcendence
degree, up to a predimension term involving a suitable monomial map.

We recall that for an integer matrix $M$ with rows
$m_1,\ldots,m_s\in\Z^n$, we have
\[
 [M]\colon\Gm n\longrightarrow\Gm s,\qquad
 u\longmapsto(u^{m_1},\ldots,u^{m_s}).
\]
For $s=0$, we take $[M]u$ to be the empty tuple, so that
$\delta_A([M]u)=0$.

For the next proposition, we fix a set $I$ and an ultrafilter $\ult$
on $I$. For each $i\in I$, we fix algebraically closed fields
$B_i\subseteq K_i$ of characteristic $p$. We put
\[
 B:=\prod_{\ult}B_i,\qquad K:=\prod_{\ult}K_i.
\]
By {\L}o\'s's theorem, both $B$ and $K$ are algebraically closed
fields of characteristic $p$. We fix an algebraically closed subfield
$A\subseteq B$. Thus
$A\subseteq B\subseteq K$, and we allow $A$ to be a proper subfield
of $B$.

For each $i\in I$, we take
\[
 x_i\in\Gm n(K_i),\qquad a_i\in K_i^m
\]
and put
\[
 x:=[x_i]_{\ult},\qquad a:=[a_i]_{\ult}.
\]

We recall from Section~\ref{intro} that
\[
\begin{aligned}
 \delta_A(x)&=2\td(x/A)-\ell_A(x),\\
 \Dd_A(x;a)&=2\td(x,a/A)-\ell_A(x).
\end{aligned}
\]
The ultralimits in the following proposition exist since the
quantities involved take only finitely many values.

\begin{proposition}\label{transfer}
With the above notation, there are an integer $0\leqslant h\leqslant n$
and an $(n-h)\times n$ integer matrix $M$ of full row rank such that
\begin{equation}\label{transferineq}
 \Dd_A(x;a)\geqslant\delta_A([M]x)+\lim_{\ult}\Dd_{B_i}(x_i;a_i).
\end{equation}
If $a$ is empty, then
\[
 h\geqslant\lim_{\ult}\td(x_i/B_i).
\]
\end{proposition}
\begin{proof}
We first indicate the idea of the proof. We use separating
transcendence bases to construct embeddings into rings of formal
power series and pass to the ultraproduct coefficientwise.
We also take $p$-adic ultralimits of bases of the lattices
of multiplicative relations. In this way, integral multiplicative
relations which disappear in the ultraproduct give rise to
$\Zp$-relations on principal units. We then apply \eqref{as}.

We denote by $e,r$ the unique nonnegative integers such that, for
$\ult$-almost all $i$,
\[
 \td(x_i,a_i/B_i)=e,\qquad \ell_{B_i}(x_i)=r.
\]
Thus $2e-r=\lim_{\ult}\Dd_{B_i}(x_i;a_i)$. We may restrict the index
set to a member of $\ult$ on which both equalities hold.
If $e=0$, then
$x_i\in\Gm n(B_i)$ for every $i$, so
$r=0$. Taking $h=0$ and $M$ to be the identity matrix, we obtain
\eqref{transferineq} from $\Dd_A(x;a)\geqslant\delta_A(x)$.

We now assume that $e>0$ and put
\[
 F_i:=B_i(x_i,a_i).
\]
Since $B_i$ is perfect, we may choose $e$ coordinates of $(x_i,a_i)$
whose differentials form a basis of $\Omega^1_{F_i/B_i}$. These
coordinates form a separating transcendence basis of $F_i$ over $B_i$.
There are only finitely many choices of coordinate positions. Restricting the
index set once more to a member of $\ult$, we may assume that these
positions are the same for every $i$. We denote the chosen coordinates
by $z_{i,1},\ldots,z_{i,e}$ and put
\[
 E_i:=B_i(z_{i,1},\ldots,z_{i,e}).
\]
We take indeterminates $t_1,\ldots,t_e$ and put
\[
 S_i:=K_i[[t_1,\ldots,t_e]].
\]
We define a $B_i$-embedding $\tau_i\colon E_i\longrightarrow S_i$ by
\[
 \tau_i(z_{i,j})=z_{i,j}+t_j\qquad (1\leqslant j\leqslant e).
\]
Every nonzero polynomial in the $z_{i,j}$ over $B_i$ is sent to a
series with nonzero constant term and hence to a unit of $S_i$.

Since $F_i/E_i$ is finite and separable, we may choose a primitive
element $c_i$ of this extension. We denote its minimal polynomial over
$E_i$ by $P_i$. Applying $\tau_i$ to the coefficients of $P_i$, we
obtain $P_i^{\tau_i}\in S_i[X]$. Since $\tau_i(z)(0)=z$ for every
$z\in E_i$, the reduction of $P_i^{\tau_i}$ modulo $(t_1,\ldots,t_e)$
is $P_i$. By separability, $c_i$ is a simple root of $P_i$. Hence,
by Hensel's lemma, there is a unique
$\widetilde c_i\in S_i$ such that
\[
 P_i^{\tau_i}(\widetilde c_i)=0,\qquad \widetilde c_i(0)=c_i.
\]
We extend $\tau_i$ to a $B_i$-embedding
$\sigma_i\colon F_i\longrightarrow S_i$ by setting
$\sigma_i(c_i)=\widetilde c_i$. Thus $\sigma_i(z)(0)=z$ for every
$z\in F_i$.

We put $S:=K[[t_1,\ldots,t_e]]$. Taking the ultraproduct of the
coefficients of each fixed monomial gives a ring homomorphism
\[
 \pi:\prod_{\ult}S_i\longrightarrow S,\qquad
 \left[\sum_{\nu\in\mathbb N^e}c_{i,\nu}t^\nu\right]_{\ult}
 \longmapsto
 \sum_{\nu\in\mathbb N^e}[c_{i,\nu}]_{\ult}t^\nu.
\]
Indeed, each coefficient of a product is a finite sum of products of
coefficients.

Since $A(x,a)\subseteq\prod_{\ult}F_i$, we may define
\[
 \sigma:=\left.\left(\pi\circ\prod_{\ult}\sigma_i\right)\right|_{A(x,a)}
 \colon A(x,a)\longrightarrow S.
\]
Since each $\sigma_i$ fixes $B_i$ pointwise and $A\subseteq B$, the
map $\sigma$ fixes $A$ pointwise. Moreover, for every
$z=[z_i]_{\ult}\in A(x,a)$ with $z_i\in F_i$, we have
\[
 \sigma(z)(0)=[\sigma_i(z_i)(0)]_{\ult}=[z_i]_{\ult}=z.
\]
In particular, $\sigma$ is an $A$-embedding.
We put
\[
 u:=\sigma(x)/x,\qquad v:=1+\sigma(a)-a,
\]
where the operations are performed coordinatewise. The entries of
$(u,v)$ are principal units.

\begin{claim}\label{cl:transferjac}
We have $\rk_{\operatorname{Frac}S}\operatorname{Jac}(u,v)=e$.
\end{claim}
\begin{proof}[Proof of Claim~\ref{cl:transferjac}]
At the $e$ chosen positions the entries of $(u,v)$ have the form
$1+t_j/z_j$ for a coordinate of $x$ and $1+t_j$ for a coordinate
of $a$, where $z_j=[z_{i,j}]_{\ult}$. The corresponding columns of
$\operatorname{Jac}(u,v)$ form an $e\times e$ diagonal matrix with
nonzero diagonal entries. Since the Jacobian has $e$ rows, its
rank is $e$.
\end{proof}

\begin{claim}\label{cl:transferrho}
We have $\rho(u)\leqslant r$.
\end{claim}
\begin{proof}[Proof of Claim~\ref{cl:transferrho}]
For each $i$, the subgroup
\[
 \Lambda_i:=\{\lambda\in\Z^n:x_i^\lambda\in B_i^\times\}
\]
has rank $n-r$ and is saturated in $\Z^n$. Indeed, if
$N\lambda\in\Lambda_i$ for some positive integer $N$, then
$(x_i^\lambda)^N\in B_i^\times$, so $x_i^\lambda\in B_i^\times$
since $B_i$ is algebraically closed. Thus $\Z^n/\Lambda_i$ is
finitely generated and torsion-free, hence free. We extend a basis
$\lambda_{i,1},\ldots,\lambda_{i,n-r}$ of $\Lambda_i$ to a basis
$\lambda_{i,1},\ldots,\lambda_{i,n}$ of $\Z^n$.

We denote by $C_i$ the matrix with these rows. By compactness of
$\mathrm{GL}_n(\Zp)$, the matrices $C_i$ have an ultralimit
$C\in\mathrm{GL}_n(\Zp)$. For $1\leqslant s\leqslant n-r$, we denote
the $s$th row of $C$ by $\lambda_s$. Putting $u_i:=\sigma_i(x_i)/x_i$,
we have $u_i^{\lambda_{i,s}}=1$, since $\sigma_i$ fixes $B_i$.
For each $j\geqslant1$ we choose $q_j\in\Z^n$ congruent to $\lambda_s$
modulo $p^j$. Then $\lambda_{i,s}\equiv q_j\bmod p^j$ for $\ult$-almost
all $i$. As the entries of $u_i$ are principal units, we obtain
\[
 u_i^{q_j}\equiv1\pmod{(t_1,\ldots,t_e)^{p^j}}
\]
for $\ult$-almost all $i$. For fixed $j$, this congruence involves
only finitely many coefficients. Applying $\pi$ therefore gives the
same congruence for $u^{q_j}$. Letting $j$ tend to infinity gives
$u^{\lambda_s}=1$.
The first $n-r$ rows of $C$ thus give $n-r$ independent $\Zp$-relations
on $u$, proving $\rho(u)\leqslant r$.
\end{proof}

We put $h:=\ell_K(u)$.

\begin{claim}\label{cl:transfergap}
We have $\ell_K(u,v)-\rho(u,v)\geqslant\max\{0,h-r\}$.
\end{claim}
\begin{proof}[Proof of Claim~\ref{cl:transfergap}]
Adjoining a principal unit $z$ to a tuple $w$ of principal units
cannot decrease $\ell_K-\rho$. Indeed, if
$\ell_K(w,z)=\ell_K(w)$, then $z^N=w^\lambda$ for some positive
integer $N$ and some integral vector $\lambda$, since all constant
terms are $1$. After tensoring with $\Q_p$ over $\Zp$ we see that
$\rho(w,z)=\rho(w)$. Otherwise $\ell_K(w,z)=\ell_K(w)+1$, while
$\rho(w,z)\leqslant\rho(w)+1$. Adjoining the entries of $v$ one at
a time, we obtain
\[
 \ell_K(u,v)-\rho(u,v)\geqslant h-\rho(u).
\]
The assertion follows from $\rho(u)\leqslant r$ by
Claim~\ref{cl:transferrho} and $\rho(u)\leqslant\ell_K(u)=h$
by Section~\ref{multiplicative}.
\end{proof}

\begin{claim}\label{cl:transfermatrix}
There is an $(n-h)\times n$ integer matrix $M$ of full row rank
such that
\begin{enumerate}
\item\label{cl:transferell} $\ell_A([M]x)=\ell_A(x)-h$.
\item\label{cl:transfertd} $\td(x,a/A([M]x))\geqslant\td(u,v/K)$.
\end{enumerate}
\end{claim}
\begin{proof}[Proof of Claim~\ref{cl:transfermatrix}]
We consider the subgroup
\[
 \Lambda:=\{\lambda\in\Z^n:u^\lambda=1\}
\]
of integral multiplicative relations on $u$. Since every monomial in
$u$ has constant term $1$, this subgroup has rank $n-h$. We choose
the rows of $M$ to form a $\Z$-basis of $\Lambda$. Then $[M]u=1$,
so $\sigma$ fixes $[M]x$.

(\ref{cl:transferell}) We have
\[
 \Gamma:=\{\lambda\in\Z^n:x^\lambda\in A^\times\}\subseteq\Lambda,
\]
since $\sigma$ fixes $A$. The subgroup of $K^\times/A^\times$ generated
by the coordinates of $[M]x$ is the image of $\Lambda$ under the map
$\lambda\mapsto x^\lambda A^\times$, whose kernel on $\Lambda$ is
$\Gamma$. Hence
\[
 \ell_A([M]x)=\rk\Lambda-\rk\Gamma=n-h-\rk\Gamma=\ell_A(x)-h.
\]

(\ref{cl:transfertd}) Since $\sigma$ fixes $A([M]x)$ pointwise and
$A([M]x)\subseteq K$, we obtain
\[
\begin{aligned}
 \td(x,a/A([M]x))
 &=\td(\sigma(x),\sigma(a)/A([M]x))\\
 &\geqslant\td(\sigma(x),\sigma(a)/K)\\
 &=\td(u,v/K),
\end{aligned}
\]
where the last equality follows from
$K(\sigma(x),\sigma(a))=K(u,v)$.
\end{proof}

\noindent\emph{Conclusion of the proof of Proposition~\ref{transfer}.}
By \eqref{as} and Claims~\ref{cl:transferjac} and~\ref{cl:transfergap},
we have
\[
\begin{aligned}
 \td(u,v/K)&\geqslant e+\ell_K(u,v)-\rho(u,v)\\
 &\geqslant e+\max\{0,h-r\}.
\end{aligned}
\]
We take $M$ as in Claim~\ref{cl:transfermatrix}. By additivity of
transcendence degree and Claim~\ref{cl:transfermatrix}(\ref{cl:transferell}),
we obtain
\[
\begin{aligned}
 \Dd_A(x;a)
 &=2\td(x,a/A)-\ell_A(x)\\
 &=\delta_A([M]x)+2\td(x,a/A([M]x))-h.
\end{aligned}
\]
Therefore, by Claim~\ref{cl:transfermatrix}(\ref{cl:transfertd}) and
the above lower bound on $\td(u,v/K)$, we have
\[
\begin{aligned}
 \Dd_A(x;a)&\geqslant\delta_A([M]x)+2\td(u,v/K)-h\\
 &\geqslant\delta_A([M]x)+2e+2\max\{0,h-r\}-h\\
 &\geqslant\delta_A([M]x)+2e-r\\
 &=\delta_A([M]x)+\lim_{\ult}\Dd_{B_i}(x_i;a_i),
\end{aligned}
\]
where the last inequality follows from
$2\max\{0,h-r\}\geqslant h-r$. This proves \eqref{transferineq}.

Finally, if $a$ is empty, then $v$ is also empty. By the above
lower bound on $\td(u,v/K)$, we obtain
\[
 e\leqslant\td(u/K)\leqslant\ell_K(u)=h,
\]
where the second inequality follows from the fact that algebraic
independence over $K$ implies multiplicative independence modulo
$K^\times$.
\end{proof}

We now deduce three consequences of Proposition~\ref{transfer}.
Corollary~\ref{abs} proves Item~(1) of Theorem~\ref{main}
and gives an inequality for the predimension in ultraproducts which
we shall use in the proof of Proposition~\ref{rich} to construct a
free green element. Corollary~\ref{rot} gives the definability of
rotundity in algebraic families, which we shall use to axiomatise
\eqref{ec} and thus prove Item~(2) of Theorem~\ref{main}. Finally,
Corollary~\ref{open} will be used in Lemma~\ref{upper} to obtain
upper bounds on Morley ranks.

\begin{definition}\label{kpdef}
We denote by $\K$ the class of pairs $(K,U)$ satisfying the following
conditions.
\begin{enumerate}
\item $K\models\mathrm{ACF}_p$.
\item $U$ is a divisible torsion-free subgroup of $K^\times$.
\item $\delta(x)\geqslant0$ for every finite tuple $x$ from $U$.
\end{enumerate}
\end{definition}

\begin{corollary}[Predimension in ultraproducts]\label{abs}\label{consequences}
The class $\K$ is elementary. In an ultraproduct
$(K,U)=\prod_{\ult}(K_i,U_i)$ of members of $\K$, for $x_i\in U_i^n$,
$a_i\in K_i^l$ and $(x,a)=[(x_i,a_i)]_{\ult}$, we have
\[
 \Dd(x;a)\geqslant\lim_{\ult}\Dd(x_i;a_i).
\]
\end{corollary}
\begin{proof}
By {\L}o\'s's theorem, $K\models\mathrm{ACF}_p$ and $U$
is a divisible torsion-free subgroup of $K^\times$. We first prove that
$\delta(x)\geqslant0$ for every $x\in U^n$ by induction on $n$, the
case $n=0$ being clear.

We write $x=[x_i]_{\ult}$ with $x_i\in U_i^n$ and apply
Proposition~\ref{transfer} with $a$ empty, $B_i=\F$ and $A$ the diagonal
copy of $\F$. If $\lim_{\ult}\td(x_i/\F)=0$, then for $\ult$-almost
all $i$ every coordinate of $x_i$ belongs to $(\F)^\times$ and hence
is torsion. Since $U_i$ is torsion-free, all coordinates of $x$ are
$1$. Otherwise, $h\geqslant\lim_{\ult}\td(x_i/\F)>0$, so
$[M]x\in U^{n-h}$ is shorter than $x$. By \eqref{transferineq} and
the induction hypothesis,
\[
 \delta(x)\geqslant\delta([M]x)+\lim_{\ult}\delta(x_i)
 \geqslant\lim_{\ult}\delta(x_i)\geqslant0.
\]
Thus $(K,U)\in\K$. We now apply Proposition~\ref{transfer} with the same
base fields and arbitrary auxiliary tuples $a_i$. Since $[M]x$ is
green, we have
\[
 \Dd(x;a)\geqslant\delta([M]x)+\lim_{\ult}\Dd(x_i;a_i)
 \geqslant\lim_{\ult}\Dd(x_i;a_i).
\]

We have shown that $\K$ is closed under ultraproducts. Since the
predimension of a tuple is preserved under field extensions, $\K$
is also closed under elementary substructures and hence under
ultraroots. Therefore, $\K$ is elementary.
\end{proof}

We recall from Section~\ref{intro} that an irreducible subvariety
$V\subseteq\Gm n$ is \emph{rotund} if
\[
 2\dim\overline{[M]V}\geqslant\rk M
\]
for every integer matrix $M$ with $n$ columns. We show that, in an
algebraic family, it suffices to consider finitely many such matrices.

\begin{corollary}[Definability of rotundity]\label{rot}
Let $(V_b)_{b\in B}$ be an algebraic family of irreducible
subvarieties of $\Gm n$. There are integer matrices $N_1,\ldots,N_l$,
each with $n$ columns, such that for every $b\in B$ the following
conditions are equivalent.
\begin{enumerate}
\item[(i)] $V_b$ is rotund.
\item[(ii)] For every $j\in\{1,\ldots,l\}$, we have
\[
 2\dim\overline{[N_j]V_b}\geqslant\rk N_j.
\]
\end{enumerate}
Consequently, the set $\{b\in B:V_b\text{ is rotund}\}$ is constructible.
\end{corollary}
\begin{proof}
We enumerate all integer matrices with $n$ columns as
$N_1,N_2,\ldots$. If no finite list suffices, then for each $i$
we can choose $V_i=V_{b_i}$ and an integer matrix $M_i$ such that
\[
 2\dim\overline{[N_j]V_i}\geqslant\rk N_j\quad(1\leqslant j\leqslant i),
 \qquad 2\dim\overline{[M_i]V_i}<\rk M_i.
\]
We choose algebraically closed fields $C_i$ containing $b_i$ and the
parameters defining the family, and points $x_i$ generic on $V_i$
over $C_i$ in algebraically closed extensions $K_i$ of $C_i$.
For a nonprincipal ultrafilter $\ult$ on $\mathbb N$, we put
\[
 A=\prod_{\ult}C_i,\qquad K=\prod_{\ult}K_i,\qquad
 b=[b_i]_{\ult},\qquad x=[x_i]_{\ult},\qquad V=V_b.
\]
By {\L}o\'s's theorem,
\[
 V(K)=\prod_{\ult}V_i(K_i).
\]
Moreover, $x$ is generic on $V$ over $A$. This follows from
{\L}o\'s's theorem applied to the pairs $(K_i,C_i)$, since genericity
is expressed by a partial type in the language of pairs of fields.

For each fixed $j$, the inequality for $N_j$ is definable in the
parameter of the family, by definability of dimension in $\mathrm{ACF}_p$.
It holds for all $i\geqslant j$, so it holds for $V$. Thus $V$ is
rotund.

We put $t=\dim V$ and choose $s$ such that $\rk M_i=s$ for
$\ult$-almost all $i$. We take $B_i$ to be the algebraic closure of
$C_i([M_i]x_i)$ in $K_i$. For $\ult$-almost all $i$, we have
$\dim V_i=t$ and
\[
 \td(x_i/B_i)=t-\td([M_i]x_i/C_i)
 =t-\dim\overline{[M_i]V_i}>t-s/2.
\]
For these $i$, we also have $\ell_{B_i}(x_i)\leqslant n-s$, since
$s$ independent rows of $M_i$ give relations modulo $B_i^\times$.
Thus $\delta_{B_i}(x_i)>2t-n$ for $\ult$-almost all $i$. Since these
predimensions are integers, $\lim_{\ult}\delta_{B_i}(x_i)>2t-n$.

By rotundity, no nontrivial character is constant on $V$, so
$\ell_A(x)=n$. For every fixed integer matrix $M$ with $n$ columns,
\[
 \delta_A([M]x)
 =2\dim\overline{[M]V}-\rk M\geqslant0.
\]
We apply Proposition~\ref{transfer} with $a$ empty and the fields
$B_i$ chosen above. For the matrix $M$ given by the proposition,
we obtain
\[
 2t-n=\delta_A(x)\geqslant\delta_A([M]x)+\lim_{\ult}\delta_{B_i}(x_i)
 \geqslant\lim_{\ult}\delta_{B_i}(x_i)>2t-n,
\]
a contradiction. Constructibility now follows from definability of the
finitely many dimension inequalities and quantifier elimination in
$\mathrm{ACF}_p$.
\end{proof}

We now show that condition \eqref{ec} from Section~\ref{intro} is
expressible by a first-order axiom scheme over $\K$.
In each algebraic family, irreducibility and dimension are definable
in $\mathrm{ACF}_p$, and rotundity is definable by
Corollary~\ref{rot}. To express density we require,
for every polynomial $f$ of a given degree bound which does not vanish
identically on $V$, a point $x\in U^n\cap V$ with $f(x)\ne0$.
Quantifying over the parameters of the family and the coefficients
of $f$, and varying the family and the degree bound, gives the scheme.

This proves Item~(2) of Theorem~\ref{main}.

\begin{definition}\label{tpdef}
We put
\[
 T_p:=\operatorname{Th}(\K)\cup\mathrm{(EC)}.
\]
\end{definition}

In characteristic zero, for a minimal prealgebraic variety in a torus,
\cite[Lemma~4.4]{BHMW} gives a definable generic subset on which the
relative predimension is at most zero. In the following corollary we
bound the relative predimension on a dense open subset by its value
at the generic point. We allow auxiliary coordinates, and the same
open subset works for all extensions of the base field considered below.

\begin{corollary}[Predimension on a dense open subset]\label{open}
Let $(x,a)$ be generic over an algebraically closed
field $A$ on an irreducible $A$-variety $V\subseteq\Gm n\times\mathbb A^l$.
If $\delta_A([M]x)\geqslant0$ for every integer matrix $M$ with $n$
columns, then there is a dense Zariski open subset $V^\circ$ of $V$
defined over $A$ such that
\[
 \Dd_B(y;b)\leqslant\Dd_A(x;a)
\]
for every algebraically closed field $B\supseteq A$, every field
extension $K/B$ and every $(y,b)\in V^\circ(K)$.
\end{corollary}
\begin{proof}
We put $d=\Dd_A(x;a)$ and suppose that the assertion fails.
We denote by $\mathcal I$ the family of nonempty Zariski open subsets
of $V$ defined over $A$, ordered by reverse inclusion. For every
$W\in\mathcal I$, we choose algebraically closed fields
$A\subseteq B_W\subseteq K_W$ and a point $(y_W,b_W)\in W(K_W)$
such that
\[
 \Dd_{B_W}(y_W;b_W)>d.
\]
Here we may take $K_W$ algebraically closed, since passing to its
algebraic closure changes neither $\td(y_W,b_W/B_W)$ nor
$\ell_{B_W}(y_W)$.
For each $W_0\in\mathcal I$, we put
$\mathcal I_{W_0}=\{W\in\mathcal I:W\subseteq W_0\}$.
By irreducibility of $V$, these sets have the finite intersection
property. We choose an ultrafilter $\ult$ on $\mathcal I$ containing
all of them and put
\[
 B=\prod_{\ult}B_W,\qquad K=\prod_{\ult}K_W,\qquad
 (y,b)=[(y_W,b_W)]_{\ult}.
\]
We identify $A$ with its diagonal copy in $B$. For every
$W_0\in\mathcal I$, we have
\[
 \{W\in\mathcal I:(y_W,b_W)\in W_0(K_W)\}
 \supseteq\mathcal I_{W_0}\in\ult.
\]
Thus $(y,b)\in W_0(K)$ by {\L}o\'s's theorem. This proves that $(y,b)$
is generic on $V$ over $A$. Consequently, there is an $A$-isomorphism
$A(x,a)\to A(y,b)$ sending $(x,a)$ to $(y,b)$. In particular,
\[
 \Dd_A(y;b)=d,\qquad
 \delta_A([M]y)=\delta_A([M]x)\geqslant0
\]
for every integer matrix $M$ with $n$ columns.

We apply Proposition~\ref{transfer} to the fields $B_W\subseteq K_W$ and
the tuples $(y_W,b_W)$ with base field $A$. Since the integers
$\Dd_{B_W}(y_W;b_W)$ are all greater than $d$, their ultralimit
is greater than $d$. For the matrix $M$ given by the proposition,
we therefore obtain
\[
\begin{aligned}
 d=\Dd_A(y;b)
 &\geqslant\delta_A([M]y)+\lim_{\ult}\Dd_{B_W}(y_W;b_W)\\
 &\geqslant\lim_{\ult}\Dd_{B_W}(y_W;b_W)>d,
\end{aligned}
\]
a contradiction.
\end{proof}

The open set in Corollary~\ref{open} is uniform
in $B$. All points violating the inequality lie in a single proper
Zariski closed subset of $V$ defined over $A$, even when the
algebraically closed extension $B$ of $A$ varies.

Corollaries~\ref{abs} and~\ref{rot} give the two uniformity results
needed for the construction of green fields. In particular, we
obtain these results without assuming Bays's weak $\mathrm{CIT}_p$.
We shall discuss the relationship between Proposition~\ref{transfer}
and this conjecture in Subsection~\ref{bays}.

\addtolength{\abovedisplayskip}{-2pt}
\addtolength{\belowdisplayskip}{-2pt}
\section{Strong extensions}\label{strongsection}

In this section, we study strong extensions of green fields and the
theory $T_p$ (see Definition~\ref{tpdef}). The two main results are
the consistency of $T_p$ (Proposition~\ref{ecmodel})
and the extension property for strong embeddings into sufficiently
saturated models of $T_p$ (Proposition~\ref{rich}). In the proof of
Proposition~\ref{rich}, we use Corollary~\ref{abs} to construct free
green elements. Lemma~\ref{product}, which plays a crucial role in this
construction, will also be used in Section~\ref{typesandranks} to
obtain lower bounds on Lascar ranks.

\subsection{Strong extensions and free amalgamation}\label{strongamalgamation}
For the characteristic zero counterparts of
Lemmas~\ref{tupletest}--\ref{freeamalgam}, see \cite[\S3]{P},
\cite[\S\S6--7]{BHMW}, \cite[\S3.2]{H} and \cite[\S2]{C}.

\medskip
\noindent\textbf{Notation and conventions.}
We work with pairs $(K,U)$ such that $K\models\mathrm{ACF}_p$ and
$U$ is a divisible torsion-free subgroup of $K^\times$. We do not
assume that $(K,U)\in\K$ (see Definition~\ref{kpdef}), since we shall
apply the results below to newly constructed pairs in order to show
that they belong to $\K$ (see the proofs of Lemmas~\ref{freeamalgam}
and~\ref{rotundextension}).

Unless otherwise specified, we adopt the following conventions
throughout this section.
\begin{enumerate}
\item The letters $A,B,C,D,E$ denote algebraically closed subfields
of $K$, equipped with the induced predicate $U(A):=U\cap A^\times$.
We often denote the pair $(A,U(A))$ simply by $A$.
\item For $F\subseteq K$, we take $F^{\mathrm{alg}}$ inside $K$.
We put
\[
 A\vee B:=(AB)^{\mathrm{alg}},
\]
where $AB$ is the compositum of $A$ and $B$ in $K$.
\item When constructing extensions and amalgams, we specify the new
ambient pair.
\end{enumerate}

For $u\in U(A)$ and $m\geqslant1$, the unique $m$th root of $u$ in
$U$ belongs to $A$, since it is algebraic over $A$. Thus $U(A)$ is
a $\Q$-vector space.

\begin{definition}\label{strongdef}
For $A\subseteq B$ with $\td(B/A)<\infty$, we put
\[
 \delta(B/A):=2\td(B/A)-\dim_\Q\bigl(U(B)/U(A)\bigr),
\]
where $\delta(B/A)=-\infty$ if the dimension of the quotient is infinite.
We say that $A$ is \emph{strong in $K$}, or that $K$ is a \emph{strong
extension} of $A$, and write $A\SLT K$, if
\[
 \delta(B/A)\geqslant0
 \quad\text{for every }A\subseteq B\subseteq K
 \text{ with }\td(B/A)<\infty.
\]
A \emph{strong embedding} is an embedding of pairs whose image is
strong in the target.
\end{definition}

\begin{lemma}\label{tupletest}
The following hold.
\begin{enumerate}
\item\label{tupletest:strong} We have $A\SLT K$ if and only if
$\delta_A(x)\geqslant0$ for every finite tuple $x$ from $U$.
\item\label{tupletest:class} An arbitrary pair $(K,U)$ belongs to $\K$
if and only if the following conditions hold.
\begin{enumerate}
\item[(i)] $K\models\mathrm{ACF}_p$.
\item[(ii)] $U$ is a divisible subgroup of $K^\times$.
\item[(iii)] $U\cap(\F)^\times=\{1\}$.
\item[(iv)] $\F\SLT K$.
\end{enumerate}
\end{enumerate}
\end{lemma}
\begin{proof}
\emph{Item~(\ref{tupletest:strong}).} For a green tuple $x$ the
number $\ell_A(x)$ is the $\Q$-linear rank of its entries modulo
$U(A)$, since a monomial in $x$ lies in $A^\times$ exactly when it
lies in $U(A)$. If $A\SLT K$, we therefore have
\[
 \delta_A(x)\geqslant\delta\bigl(\ac{A(x)}/A\bigr)\geqslant0.
\]
Conversely, suppose that $\delta(B/A)<0$ for some $B$ with
$t:=\td(B/A)<\infty$. We can choose $2t+1$ elements of $U(B)$
linearly independent modulo $U(A)$. For the resulting tuple $x$ we
obtain $\delta_A(x)\leqslant2t-(2t+1)<0$.

\emph{Item~(\ref{tupletest:class}).} This follows from
Definition~\ref{kpdef} and Item~(\ref{tupletest:strong}) applied to
$A=\F$, since the torsion subgroup of $K^\times$ is $(\F)^\times$.
\end{proof}

\begin{lemma}\label{comparison}
If $\td(D/(D\cap B))<\infty$, then
\begin{equation}\label{sub}
 \delta\bigl(D/(D\cap B)\bigr)\geqslant\delta\bigl((D\vee B)/B\bigr).
\end{equation}
If both sides are finite, equality holds if and only if $D$ and $B$
are linearly disjoint over $D\cap B$ and $U(D\vee B)=U(D)U(B)$.
\end{lemma}
\begin{proof}
We put $E=D\cap B$ and $J=D\vee B$. We have
\[
 \td(J/B)\leqslant\td(D/E),
\]
and, since $U(D)\cap U(B)=U(E)$, inclusion induces an injection
\[
 U(D)/U(E)\longrightarrow U(J)/U(B).
\]
These two comparisons give \eqref{sub}, also when one of the
green dimensions is infinite.

If both predimensions are finite, equality holds precisely when
both comparisons are equalities. Since $E$ is algebraically closed,
equality of the transcendence degrees is equivalent to linear
disjointness of $D$ and $B$ over $E$. The above map is surjective
exactly when $U(J)=U(D)U(B)$.
\end{proof}

\begin{lemma}\label{transitive}
Strength is transitive. An increasing union of strong subfields of
$K$ is strong in $K$. In an increasing chain of strong extensions, each member
is strong in the union.

In particular, if $A\in\K$ and $A\SLT K$, then $K\in\K$.
\end{lemma}
\begin{proof}
Relative predimension is additive in towers of finite relative
transcendence degree, with the convention
$-\infty+t=-\infty$ for $t\in\Z\cup\{-\infty\}$.

Suppose that $A\SLT B\SLT K$. For $A\subseteq D\subseteq K$
with $\td(D/A)<\infty$, we put $E=D\cap B$. By \eqref{sub},
\[
 \delta(D/A)=\delta(D/E)+\delta(E/A)
 \geqslant\delta\bigl((D\vee B)/B\bigr)+\delta(E/A)
 \geqslant0.
\]
Thus $A\SLT K$.

For both assertions concerning unions we use
Lemma~\ref{tupletest}(\ref{tupletest:strong}).
If $A=\bigcup_i A_i$ with $A_i\SLT K$, then for every finite
green tuple $x$ in $K$ we have $\td(x/A_i)=\td(x/A)$ for some $i$,
since algebraic dependence is witnessed by finitely many coefficients.
Hence $\delta_A(x)\geqslant\delta_{A_i}(x)\geqslant0$.
The other assertion follows since every finite green tuple
in the union belongs to some member of the chain.

The last assertion follows from transitivity and
Lemma~\ref{tupletest}(\ref{tupletest:class}).
\end{proof}

\begin{lemma}\label{minstrong}
Suppose that $A\SLT K$. If $A\subseteq B\cap D$ and both $B$ and $D$
have finite transcendence degree over $A$, then the relative
predimensions are finite and satisfy
\[
 \delta\bigl((B\vee D)/A\bigr)+\delta\bigl((B\cap D)/A\bigr)
 \leqslant\delta(B/A)+\delta(D/A).
\]
For each finite tuple $a$ from $K$ there exists a subfield $B$ of $K$
minimizing $\delta(B/A)$ subject to $A(a)\subseteq B$ and
$\td(B/A)<\infty$. Every such minimizer is strong in $K$.

If $\delta(B/A)=0$, then $B\SLT K$. If also $\delta(D/A)=0$, then
$B\cap D$ and $B\vee D$ both have relative predimension zero over $A$.

In particular, if $(K,U)\in\K$, then every countable subset of $K$
is contained in a countable strong subfield of $K$.
\end{lemma}
\begin{proof}
Since $A\SLT K$, all relative predimensions over $A$ under
consideration are nonnegative integers. Submodularity follows
immediately from \eqref{sub} and additivity in towers.

A minimizer exists since $\ac{A(a)}$ is an admissible candidate.
For any minimizer $B$ and any $C$ containing $B$ with
$\td(C/B)<\infty$, we have
\[
 \delta(C/B)=\delta(C/A)-\delta(B/A)\geqslant0.
\]
Thus $B\SLT K$. In particular, this holds whenever
$\delta(B/A)=0$. The assertion about $B\cap D$ and $B\vee D$
follows from submodularity and nonnegativity.

For the last assertion, we start with $\F\SLT K$ by
Lemma~\ref{tupletest}(\ref{tupletest:class}). We enumerate the given
countable set and use the assertion on minimizers to construct an
increasing chain of strong subfields, adjoining one element of the
enumeration at each step. Each subfield has finite transcendence
degree over $\F$, so the union is countable. It is strong in $K$
by Lemma~\ref{transitive}.
\end{proof}

\begin{lemma}\label{freeamalgam}
Let $A\SLT B$ and $A\SLT C$ be strong extensions in $\K$. We may
embed $B$ and $C$ over $A$ into a common algebraically closed field
so that they are linearly disjoint over $A$. With these identifications,
the pair $D$ given by
\[
 D=B\vee C,\qquad U(D)=U(B)U(C)
\]
belongs to $\K$ and satisfies $B\SLT D$ and $C\SLT D$.
We call $D$ the \emph{free amalgam} of $B$ and $C$ over $A$.
\end{lemma}
\begin{proof}
We choose the embeddings so that transcendence bases of $B$ and $C$
over $A$ are jointly algebraically independent. Since $A$ is
algebraically closed, $B$ and $C$ are linearly disjoint over $A$.
In particular, $B\cap C=A$.

The group $U(B)U(C)$ is divisible. If $bc\in B$ with $b\in U(B)$
and $c\in U(C)$, then $c\in A\cap U(C)=U(A)$, so $bc\in U(B)$.
Thus the induced predicates on $B$ and, by symmetry, on $C$ are
the original ones. All roots of unity lie in $A$, so $U(D)$ is torsion-free.

Every finite green tuple in $D$ has the form $bc$ with green tuples
$b$ in $B$ and $c$ in $C$. By linear disjointness and $B\cap C=A$,
\[
 \td(bc/B)=\td(c/B)=\td(c/A),\qquad
 \ell_B(bc)=\ell_B(c)=\ell_A(c).
\]
Hence $\delta_B(bc)=\delta_A(c)\geqslant0$ by $A\SLT C$.
Lemma~\ref{tupletest}(\ref{tupletest:strong}) gives $B\SLT D$ and,
symmetrically, $C\SLT D$. Since $B\in\K$, Lemma~\ref{transitive}
implies that $D\in\K$.
\end{proof}

\subsection{Consistency and the extension property}\label{extensionproperty}
A \emph{coherent system of roots} of a tuple $x$ is a family
$(x^{1/m})_{m\geqslant1}$ with $x^{1/1}=x$ and
$(x^{1/(mn)})^n=x^{1/m}$ for all $m,n\geqslant1$. In an algebraically
closed field we may choose such a system by successively taking roots
at the levels $1!,2!,3!,\ldots$ and obtaining the intermediate roots
by taking powers.

\begin{lemma}\label{rotundextension}
Let $(K,U)\in\K$ and let $V\subseteq\Gm n$ be an irreducible rotund
variety over $K$ with $2\dim V=n$. We take $x$ generic on $V$ over $K$
and put $D=\ac{K(x)}$. We choose a coherent system of roots of $x$ in
$D$ and let $U(D)$ be the subgroup generated by $U$ and all coordinates
of these roots. Then $(D,U(D))\in\K$, $K\SLT D$ and $\delta(D/K)=0$.
\end{lemma}
\begin{proof}
The group $U(D)$ is divisible. Every green tuple
$y$ in $D$ can be written as
\[
 y=c\cdot[M](x^{1/m}),\qquad c\in U^{|y|},\quad
 M\in\mathrm{Mat}_{|y|\times n}(\Z),\quad m\geqslant1.
\]
Rotundity gives $\ell_K(x)=n$. Thus if $y$ lies in $K$, raising to the
$m$th power gives $M=0$, so $y=c$. Hence $U(D)$ induces $U$ on $K$
and is torsion-free. For arbitrary $y$ as above we have
\[
 \delta_K(y)=2\dim\overline{[M]V}-\rk M\geqslant0,
\]
since $y^m=c^m\cdot[M]x$ and the power map is finite.
Consequently $K\SLT D$ and $D\in\K$ by
Lemma~\ref{tupletest}(\ref{tupletest:strong}) and Lemma~\ref{transitive}.
The classes of the coordinates of $x$ form a basis of $U(D)/U$,
since $\ell_K(x)=n$ and the chosen roots generate $U(D)$ over $U$.
Hence $\delta(D/K)=2\dim V-n=0$.
\end{proof}

\begin{proposition}\label{ecmodel}
The theory $T_p$ is consistent.
\end{proposition}
\begin{proof}
Starting with $(\F,\{1\})$, we construct a chain of countable strong
extensions. At each stage we enumerate all varieties as in \eqref{ec}
defined over the current field. We apply Lemma~\ref{rotundextension}
successively to adjoin a green generic point of each variety over the
field constructed so far and take the union as the next stage.
At each union the preceding fields remain strong by
Lemma~\ref{transitive}, so the union belongs to $\K$. After $\omega$
stages every such $V$ and every nonempty open subset of it defined over
the union are defined over some common stage. The point adjoined at the
next stage lies in this open subset. Thus the final union satisfies
\eqref{ec} and is a countable model of $T_p$.
\end{proof}

In what follows, an \emph{$\aleph_1$-saturated pair} is a pair realizing
every complete type in finitely many variables over a countable set of
parameters in the language of rings with $U$. This is model-theoretic
saturation. For a subgroup $H$ of an abelian group $G$ we continue to
write $\operatorname{Sat}_G(H)$ for its saturation in the sense of
Section~\ref{multiplicative}.

For the extension property in characteristic zero, see
\cite[Lemmas~3.25 and~3.30]{C}. The construction of an
uncoloured generic element as the sum of two successive green generic
elements appears in the proof of \cite[Lemma~3.30, Case~4]{C}.
In our construction of a free green element, we shall use
Lemma~\ref{product} together with the ultraproduct estimate of
Corollary~\ref{abs}.

\begin{lemma}\label{zero}
Let $A\SLT B$ in $\K$. Suppose that $\td(B/\F)<\infty$
and $\delta(B/A)=0$. Every strong embedding of $A$ into
an $\aleph_1$-saturated pair $(K,U)\models T_p$ extends to a strong
embedding of $B$ into $(K,U)$.
\end{lemma}
\begin{proof}
We identify $A$ with its image in $K$. We choose a tuple $x$ in $U(B)$
whose classes form a basis of $U(B)/U(A)$ and put $n=|x|$.
Since $A\SLT B$ and $\delta(B/A)=0$, Lemma~\ref{tupletest}(\ref{tupletest:strong})
gives
\[
 n\leqslant2\td(x/A)\leqslant2\td(B/A)=n.
\]
Thus $B=\ac{A(x)}$. We may assume $n>0$, since otherwise $B=A$.

For each $m\geqslant1$, let $x_m$ be the unique green $m$th root
of $x$ in $B$ and put $V_m=\loc(x_m/A)$. We have
$2\dim V_m=n$ and $\ell_A(x_m)=n$. For every integer matrix $M$
with $n$ columns, Lemma~\ref{tupletest}(\ref{tupletest:strong}) gives
\[
 2\dim\overline{[M]V_m}=2\td([M]x_m/A)
 \geqslant\ell_A([M]x_m)=\rk M.
\]
Thus every $V_m$ is rotund.

We seek a tuple $y\in U^n$ such that, for every $m$, its unique green
$m$th root $y_m$ is generic on $V_m$ over $A$. These requirements
form a partial type in $y$ over $A$, since $y_m$ is definable from
$y$ in the pair. A finite part involves finitely many levels $m$.
We take a common multiple $N$ of these levels. The maps
$z\mapsto z^{N/m}$ send $x_N$ to $x_m$, so the finitely many open
conditions pull back to a nonempty open subset of $V_N$. By
\eqref{ec} it contains a green point $z$, and $y=z^N$ realizes
this finite part.

The field $A$ is countable, since it has finite transcendence degree
over $\F$. By $\aleph_1$-saturation of the pair, we obtain $y$ satisfying
all the requirements. The maps $x_m\mapsto y_m$ give compatible
$A$-isomorphisms at all root levels and hence extend to a field embedding
of $B$ into $K$. Its image is $D=\ac{A(y)}$. The embedding takes
$U(B)$ into $U(D)$, since the coordinates of the $x_m$ together with
$U(A)$ generate $U(B)$. An additional green direction in $D$ would
give $\dim_\Q(U(D)/U(A))>n=2\td(D/A)$, contrary to $A\SLT K$.
Thus the embedding preserves the predicate exactly, and $D\SLT K$
by Lemma~\ref{minstrong}.
\end{proof}

\begin{lemma}\label{product}
Let $A\in\K$ have finite transcendence degree and let
$x_1,\ldots,x_s$ be algebraically independent over $A$. In each
$\ac{A(x_i)}$ we take as green subgroup the group generated by $U(A)$
and the coordinates of a coherent system of roots of $(x_i,1-x_i)$.
Let $B$ be the free amalgam of these $s$ extensions over $A$.
Then $\delta(B/A)=0$. If $B\SLT K$, every algebraically closed
subfield $D$ of $K$ containing $A$ and $w:=\prod_{j=1}^s x_j$ with
$\td(D/A)<\infty$ and $\delta(D/A)=0$ contains $B$.
\end{lemma}
\begin{proof}
Every nontrivial monomial in $(x_i,1-x_i)$ is transcendental
over $A$, as we see from its orders at $0$ and $1$. Thus the curve
$X+Y=1$ in $\Gm 2$ is rotund. By Lemma~\ref{rotundextension},
each factor is a strong extension of $A$ of
relative predimension zero. By Lemma~\ref{freeamalgam}, the same holds
for the free amalgam of any subfamily, since both transcendence degree
and green dimension over $A$ add in a free amalgam. Since
$A\SLT B\SLT K$, we have $A\SLT K$ by Lemma~\ref{transitive}.
By Lemma~\ref{minstrong} we may replace $D$ by $D\cap B$. We fix $i$ and put $E=\ac{A(x_j:j\ne i)}$,
$w_i:=\prod_{j\ne i}x_j=w/x_i$. Then $D\vee E=B$. All terms in
the submodularity inequality over $A$ are zero. Hence equality holds
in \eqref{sub} for $D,E$. By Lemma~\ref{comparison}, $D,E$ are linearly
disjoint over $F=D\cap E$ and $U(B)=U(D)U(E)$. We choose $c\in U(E)$ with
\[
                   c(1-x_i)=c-\frac{c}{w_i}w\in D.
\]
Since $1,w$ are linearly independent over $E$, we may extend them
to an $F$-basis of $D$. By linear disjointness this basis remains
linearly independent over $E$. Comparing coefficients, we obtain
$c,c/w_i\in F$. Thus $w_i\in D$ and $x_i\in D$.
\end{proof}

\begin{proposition}\label{rich}
Let $A\SLT B$ in $\K$ with $\td(B/\F)<\infty$.
Every strong embedding of $A$ into an $\aleph_1$-saturated pair
$(K,U)\models T_p$ extends to a strong embedding of $B$ into $(K,U)$.
\end{proposition}
\begin{proof}
We identify $A$ with its image in $K$. We first find a
\emph{free green} over $A$ in $K$,
that is, a transcendental green $g$ with $\ac{A(g)}\SLT K$ of relative
predimension one.

For each positive integer $s$, we consider the strong extension
$A\SLT B_s$ constructed in Lemma~\ref{product}. Since
$\delta(B_s/A)=0$, by Lemma~\ref{zero} we may assume that
$B_s\SLT K$. We put
\[
 g_s:=\prod_{j=1}^s x_j,
\]
where $x_1,\ldots,x_s$ are as in Lemma~\ref{product}.
For every green tuple $b$ in $K$ with $1+|b|<s$, we have
\[
 \delta_A(g_s,b)\geqslant1.
\]
Indeed, otherwise, by the strength of $A$ in $K$, we have
\[
 \delta(\ac{A(g_s,b)}/A)=0.
\]
By Lemma~\ref{product}, this implies that
\[
 B_s\subseteq\ac{A(g_s,b)},
\]
which is impossible, since
\[
 s=\td(B_s/A)\leqslant 1+|b|<s.
\]

We take a nonprincipal ultrafilter $\ult$ on the positive integers
and put
\[
 (K^*,U^*):=(K,U)^{\mathbb N_{>0}}/\ult,
 \qquad g^*:=[g_s]_{\ult}.
\]

\begin{claim}\label{cl:freegreen}
For every finite tuple $b$ from $U^*$, we have
\[
 \delta_A(g^*,b)\geqslant1.
\]
\end{claim}
\begin{proof}[Proof of Claim~\ref{cl:freegreen}]
We write $b=[b_s]_{\ult}$, where $b_s\in U^{|b|}$.
Let $u$ be a basis of the $\Q$-vector space $U(A)$ and let $a$
be a transcendence basis of $A$ over $\F$. For every green tuple $y$,
we have
\[
 \delta_A(y)=\Dd(u,y;a)-\delta(A/\F).
\]
Therefore, by Corollary~\ref{abs},
\[
 \delta_A(g^*,b)\geqslant\lim_{\ult}\delta_A(g_s,b_s)\geqslant1,
\]
where the last inequality follows from the estimate for $g_s$ above,
since $1+|b|<s$ for all sufficiently large $s$.
\end{proof}

Since $A$ is countable and $(K,U)$ is $\aleph_1$-saturated,
we may choose $g\in U$ realizing $\operatorname{tp}(g^*/A)$.
Moreover, $(K^*,U^*)$ is $\aleph_1$-saturated by
\cite[Theorem~6.1.1]{CK}. Hence, for every finite tuple $b$ from $U$,
there is a tuple $b^*$ from $U^*$ such that
\[
 \operatorname{tp}(g,b/A)=\operatorname{tp}(g^*,b^*/A).
\]
Therefore, by Claim~\ref{cl:freegreen},
\[
 \delta_A(g,b)=\delta_A(g^*,b^*)\geqslant1.
\]
Taking $b$ empty shows that $g$ is transcendental over $A$.
For any $D$ containing $A(g)$ with $\td(D/A)<\infty$, we take $b$
representing a basis of $U(D)/U(A)$. Then
$\delta(D/A)\geqslant\delta_A(g,b)\geqslant1$.
As $\delta(\ac{A(g)}/A)\leqslant1$, Lemma~\ref{minstrong} shows
that $g$ is free.

We now prove by induction on $\td(B/A)$ that the given strong
embedding of $A$ into $K$ extends to a strong embedding of $B$ into $K$.
The case $B=A$ is clear. Suppose that $B\ne A$. We distinguish
three cases.

\emph{Case~1. There is an intermediate extension of relative
predimension zero.}
Let $A\subsetneq D\subseteq B$ with $\delta(D/A)=0$.
Then $D\SLT B$ by Lemma~\ref{minstrong}. We apply Lemma~\ref{zero}
to extend the embedding to $D$ and apply induction over $D$.

\emph{Case~2. There are new green elements and Case~1 does not apply.}
Let $u\in U(B)\setminus U(A)$. Then
$\delta(\ac{A(u)}/A)=1$, the least possible positive value.
By Lemma~\ref{minstrong}, $\ac{A(u)}\SLT B$, so $u$ is free over $A$ in $B$.
This extension is unique up to isomorphism over $A$ since the coherent roots of
a transcendental have a unique field type. We embed it as above and
apply induction over $\ac{A(u)}$.

\emph{Case~3. There are no new green elements.}
We need a strong uncoloured transcendental. We take successive free greens $u,v$ over $A$ and put
$y=u+v$. No nonconstant monomial in $u,v$ is algebraic over $A(y)$,
as we see by substituting $v=y-u$. Hence $\ac{A(y)}$ has no new
greens and has relative predimension two, the same as
$\ac{A(u,v)}$. Their relative transcendence degree is one, so there is no
proper intermediate algebraically closed field. Hence
$\ac{A(y)}\SLT\ac{A(u,v)}\SLT K$, so $\ac{A(y)}\SLT K$ by
Lemma~\ref{transitive}. For a transcendental $z\in B$
over $A$, the field $\ac{A(z)}$ is strong in $B$ since there are no
new greens. We map $z$ to $y$, extend to the algebraic closures over
$A$ and apply induction. This completes the proof.
\end{proof}

\addtolength{\abovedisplayskip}{1pt}
\addtolength{\belowdisplayskip}{1pt}
\section{Types and ranks}\label{typesandranks}

\subsection{Completeness, stability and Morley ranks}\label{completenessandranks}
We complete the proof of Theorem~\ref{main}
(see \cite[Theorem~6.6]{BHMW}, \cite[Fact~3.6]{H} and
\cite[\S4]{C} for the characteristic zero case).
We work in the language of rings with the unary predicate $U$.
The theory $T_p$ of Definition~\ref{tpdef} is consistent by
Proposition~\ref{ecmodel}. We prove completeness by a back-and-forth
argument using Proposition~\ref{rich}. Toric Kummer finiteness
(Lemma~\ref{kummer}) gives finiteness of types over a fixed locus
(Lemma~\ref{fixedlocus}), from which we deduce $\omega$-stability.
For the upper bounds on Morley ranks we also use Corollary~\ref{open}.

\begin{lemma}\label{backforth}
The theory $T_p$ is complete. Every isomorphism of pairs between strong
subfields of two $\aleph_1$-saturated models of $T_p$ is a partial
elementary map.
\end{lemma}
\begin{proof}
This is the standard back-and-forth argument for rich structures
(see \cite[Remark~2.13 and Lemma~2.14]{C}). Indeed, by
Lemma~\ref{minstrong} and Proposition~\ref{rich}, the isomorphisms
between strong subfields of finite transcendence degree of two
$\aleph_1$-saturated models of $T_p$ form a back-and-forth system.
This system is nonempty by Lemma~\ref{tupletest}(\ref{tupletest:class}).
Thus every map in the system is elementary and, since every model
of $T_p$ has an $\aleph_1$-saturated elementary extension, $T_p$ is
complete.

The remaining assertion follows from Lemmas~\ref{transitive}
and~\ref{minstrong}, since every finite tuple in a strong subfield
$A$ lies in some $B\SLT A$ of finite transcendence degree.
\end{proof}

The following lemma is a special case of results on Kummer theory
in arbitrary characteristic (see \cite[Theorem~2.3]{BZ} and
\cite[Proposition~2.3]{BGH}). We give an elementary proof using
Lemma~\ref{satlemma}.

\begin{lemma}[Toric Kummer finiteness]\label{kummer}
Let $F$ be a finitely generated field extension of an algebraically
closed field $A$ of characteristic $p$. If $x=(x_1,\ldots,x_n)\in
(F^\times)^n$ is multiplicatively independent modulo $A^\times$, then
the action of $\operatorname{Aut}(\ac F/F)$ on the coherent systems
of roots of $x$ in $\ac F$ has finitely many orbits.
\end{lemma}
\begin{proof}
We denote by $B$ the subgroup of $F^\times/A^\times$ generated by
the classes of the $x_i$ and by $B'$ its saturation. By
Lemma~\ref{satlemma}, $h=[B':B]$ is finite.

For $m$ prime to $p$, we choose $y$ with $y^m=x$. Since
$\mu_m\subseteq A$, the group $\Gamma=\operatorname{Aut}(\ac F/F)$
acts on $y\mu_m^n$ by translations from
$H=\{\sigma(y)/y:\sigma\in\Gamma\}$. The number of orbits is
$[\mu_m^n:H]=|H^\perp|$, where the annihilator is taken under the
perfect pairing $(a,\zeta)\mapsto\zeta^a$ between $(\Z/m\Z)^n$
and $\mu_m^n$. Thus $a\in H^\perp$ if and only if $y^a\in F$,
since $y^a$ is separable over $F$. The map
\[
 H^\perp\longrightarrow B'/B,\qquad a\longmapsto [y^a]
\]
is well defined since $(y^a)^m=x^a$ and changing the lift of $a$
multiplies $y^a$ by a monomial in $x$. It is injective since
$y^a=c x^b$ with $c\in A^\times$ and $b\in\Z^n$ implies
$x^{a-mb}=c^m$, whence $a=mb$ by independence.

Thus there are at most $h$ orbits at every level, since $p$-power
roots are unique. By compactness of $\Gamma$, two nonconjugate
coherent systems are nonconjugate at some level. For $h+1$ pairwise
nonconjugate systems, a common multiple of the levels separating
the pairs would therefore give more than $h$ orbits, a contradiction.
\end{proof}

We now turn to counting types and computing Morley ranks. For both
purposes, we associate with each finite tuple over a countable strong
subfield a pair of nonnegative integers. The first measures the
predimension and the second will be used in the induction in
Lemma~\ref{upper}.

From now on, we work in a monster model $(K,U)$ of $T_p$. By
Lemma~\ref{minstrong}, every countable subset of $K$ is contained
in a countable strong subfield.

For a countable strong subfield $A$ of $K$ and a finite tuple $a$
from $K$, we put
\[
 (d_A(a),t_A(a))=
 \min_{\mathrm{lex}}\{(\delta(B/A),\td(B/A)):
 A(a)\subseteq B\subseteq K,\ B=\ac B,\ \td(B/A)<\infty\}.
\]
Thus we first minimize the relative predimension and then the
transcendence degree. We write $(d,t)$ for this pair when $A,a$ are clear.
Every field $B$ attaining the minimum is strong in $K$ by
Lemma~\ref{minstrong}.

The following lemma isolates the finiteness argument in the proof
of $\omega$-stability in characteristic zero (see Poizat \cite{P}
and Caycedo \cite[Theorem~4.5]{C}). For the role of Kummer theory,
see \cite[\S4.1]{C}.

\begin{lemma}[Finiteness of types over a fixed locus]\label{fixedlocus}
Let $A$ be a countable strong subfield of $K$, let $a$ be a finite
tuple, and let $B$ attain the minimum defining $(d,t)$.
Suppose that the classes of the entries of $x\in U(B)^n$ form a
$\Q$-basis of $U(B)/U(A)$. Then
\[
 n=2t-d,\qquad B=\ac{A(x,a)}.
\]
For fixed $A$ and $V=\loc(x,a/A)$, only finitely many complete
types of $a$ over $A$ arise in this way.
\end{lemma}
\begin{proof}
The first equality follows from $d=\delta(B/A)=2t-n$.
The field $\ac{A(x,a)}$ contains the unique green $m$th roots
of $x$ for every $m\geqslant1$. Their coordinates, together with $U(A)$,
generate $U(B)$. If this field were properly contained in $B$, it would
have smaller transcendence degree and the same green subgroup, contrary
to the minimality of $d$.

We put $V=\loc(x,a/A)$. For a fixed $V$, we identify the fields
$F=A(x,a)$ arising in this way with the function field $A(V)$ by
matching the coordinates of their generic points. The entries of $x$
are multiplicatively independent modulo $A^\times$, since a monomial
in $x$ lying in $A^\times$ belongs to $U(A)$. By Lemma~\ref{kummer},
there are only finitely many Galois orbits over $F$ of possible
coherent systems of green roots of $x$.

If two such systems lie in the same orbit, the resulting isomorphism
of the algebraic closures over the identified function fields sends
one tuple $a$ to the other and preserves the green subgroup, by the
description of $U(B)$ above. Since the two subfields are strong,
Lemma~\ref{backforth} shows that the tuples have the same complete
type over $A$ in the pair.
\end{proof}

It follows that $T_p$ is $\omega$-stable. Indeed, there are only
countably many loci over a countable strong subfield, and by
Lemma~\ref{minstrong} every countable set is contained in such a subfield.

We write $\mrk(a/A)$ for the Morley rank of
$\operatorname{tp}(a/A)$ in $T_p$.
For a countable parameter set $N$, every $N$-definable
set of rank at least $\beta$ contains a realization of
a type over $N$ of rank at least $\beta$.
Indeed, we may exclude all $N$-definable sets of smaller
rank by compactness, since no finite union of them
covers the given set.

For the general approach to bounding Morley ranks in Hrushovski
constructions, we refer to \cite[\S2.5]{W}. For green fields in
characteristic zero, see \cite[\S4.3]{C} and, for existential
formulas bounding predimension and dimension from above,
\cite[Lemma~10.3]{BHMW}. Here Corollary~\ref{open} gives a single
dense open subset on which the predimension bound holds over every
algebraically closed extension of the base field. We use this
uniformity to bound Morley ranks directly, without first describing
forking independence.

\begin{lemma}\label{upper}
For every countable strong subfield $A$ and every finite tuple $a$,
we have
\[
 \mrk(a/A)\leqslant\omega\cdot d_A(a)+t_A(a).
\]
\end{lemma}
\begin{proof}
We argue by induction on $\beta=\omega\cdot d+t$, simultaneously for
all $A$ and $a$. We choose $B,x$ as in Lemma~\ref{fixedlocus} and put
\[
 V=\loc(x,a/A)\subseteq\Gm n\times\mathbb A^{|a|}.
\]
We have $\dim V=t$, $\ell_A(x)=n$ and $\Dd_A(x;a)=2t-n=d$.
For every integer matrix $M$ with $n$ columns, $[M]x$ is green,
so $\delta_A([M]x)\geqslant0$ by Lemma~\ref{tupletest}(\ref{tupletest:strong}).
By Corollary~\ref{open}, we can choose a dense
Zariski open subset $V^\circ\subseteq V$ defined over $A$ such that
\[
 \Dd_N(y;b)\leqslant d
 \quad\text{for every algebraically closed }A\subseteq N\subseteq K
 \text{ and every }(y,b)\in V^\circ(K).
\]
The same open set works for all $N$. Since $(x,a)$ is generic on $V$
over $A$, it lies in $V^\circ$. It follows that $a$ belongs to the $A$-definable set
\[
 X=\{b\in K^{|a|}:(y,b)\in V^\circ(K)\text{ for some }y\in U^n\}.
\]

We fix a countable strong $N$ containing $A$ and take $b\in X$
with witness $y$. We put $D=\ac{N(y,b)}$ and
$(d',t')=(d_N(b),t_N(b))$. Since $\dim_\Q(U(D)/U(N))\geqslant\ell_N(y)$,
we have
\[
 d'\leqslant\delta(D/N)\leqslant\Dd_N(y;b)\leqslant d.
\]
If $d'=d$, then $D$ minimizes the predimension and
\[
 t'\leqslant\td(D/N)=\td(y,b/N)\leqslant\dim V=t.
\]
If also $t'=t$, then $(y,b)$ is generic on $V$ over $N$, and
\[
 \ell_N(y)=2t-d=n=\dim_\Q(U(D)/U(N)).
\]
Thus $D$ attains the lexicographic minimum for $b$ over $N$ and
the classes of the entries of $y$ form a basis of $U(D)/U(N)$.
By Lemma~\ref{fixedlocus} applied over $N$ with locus $V$, only
finitely many types of $b$ over $N$ occur in this equality case.

If $\mrk(X)>\beta$, there are infinitely many pairwise disjoint
definable subsets of $X$ of rank at least $\beta$. We choose countably
many of them and use Lemma~\ref{minstrong} to find a countable strong
$N$ containing $A$ and all their parameters. By the preceding
observation, these subsets give
distinct types over $N$ of rank at least $\beta$. The induction
hypothesis excludes all pairs $(d',t')$ lexicographically smaller than
$(d,t)$, and we have just proved finiteness for $(d',t')=(d,t)$.
This contradiction proves $\mrk(a/A)\leqslant\mrk(X)\leqslant\beta$.
\end{proof}

\begin{proof}[Conclusion of the proof of Theorem~\ref{main}]
We first prove the upper bounds. We fix a countable strong subfield
$A$. For $a\in K\setminus A$ and $C=\ac{A(a)}$ we have
\[
 d_A(a)\leqslant\delta(C/A)=2-\dim_\Q(U(C)/U(A)).
\]
Thus $d_A(a)\leqslant2$, and $d_A(a)\leqslant1$ if $a$ is green.
In either case, if the bound is attained, $C$ is strong in $K$ by
Lemma~\ref{minstrong}. If $d_A(a)=2$, then $U(C)=U(A)$. If $a$
is green and $d_A(a)=1$, then $a$ is a free green over $A$.
In each case the pair $C$ with the distinguished element $a$ is
unique up to isomorphism over $A$, since in the green case the
coherent roots of a transcendental have a unique field type over
$A$ (see Case~2 of the proof of Proposition~\ref{rich}).

By Lemma~\ref{backforth}, there is at most one such type
over $A$ in each case. Since $\mrk(a/A)<\omega\cdot(d_A(a)+1)$ by
Lemma~\ref{upper}, at most one complete $1$-type over $A$ containing
$U(x)$ has rank at least $\omega$, and at most one complete $1$-type
over $A$ has rank at least $\omega\cdot2$.

For $(X,\beta)=(U,\omega)$ or $(K,\omega\cdot2)$, if
$\mrk(X)>\beta$, we could choose countably many pairwise disjoint
definable subsets of $X$ of rank at least $\beta$. By
Lemma~\ref{minstrong}, we may take a countable strong subfield
containing all their parameters. As in the proof of Lemma~\ref{upper},
these subsets would give distinct types of rank at least $\beta$
over this subfield, a contradiction. Thus
\[
 \mrk(U)\leqslant\omega,\qquad \mrk(K)\leqslant\omega\cdot2.
\]

For the lower bounds, we use the idea of considering towers of
arbitrarily large length in which each extension has relative
predimension zero (see \cite[proof of Lemma~4.13]{C}).
Lemma~\ref{product} provides an explicit construction of such towers.

We write $\urk$ for Lascar rank and $\acl$ for algebraic closure in the pair.
Over a strong $A$ of finite transcendence degree we freely amalgamate the
extension $B$ of Lemma~\ref{product} with a free green $g$. By
Proposition~\ref{rich} we realize this amalgam strongly. We put
$C_i=\ac{A(g,x_1,\dots,x_{i-1})}$, which is strong by the free
amalgamation construction. By Lemma~\ref{freeamalgam} and
Proposition~\ref{rich}, we may realize over $C_i$ arbitrarily many
freely amalgamated copies of the extension $\ac{C_i(x_i)}/C_i$,
where both fields carry the induced predicate. By
Lemma~\ref{backforth}, the corresponding realizations of $x_i$
have the same type over $C_i$. Thus $x_i\notin\acl(C_i)$ in the pair. On the other hand $x_1,\dots,x_s\in\acl(A,w)$ in
the pair. Indeed Lemma~\ref{product} forces every conjugate of $B$
over $A,w$ to contain $B$, hence to equal it. Thus each orbit is
countable.
By saturation and homogeneity of the monster model, every
nonalgebraic type over the countable parameter set $A\cup\{w\}$
has uncountably many conjugate realizations. Thus $w$ and
$(x_1,\dots,x_s)$ are interalgebraic over $A$.

Over $B$ we may replace $g$ by $gw$ without changing its type,
since both freely generate the same strong green extension. Hence
the Lascar inequalities give
\[
  \urk(g/A)=\urk(gw/A)\geqslant\urk(gw/Ag)=\urk(w/Ag)\geqslant s .
\]
As $s$ is arbitrary, the free green type has rank at least $\omega$.
For successive free greens $u,v$ over $A$ this gives
$\urk(u,v/A)\geqslant\omega\cdot2$. For $y=u+v$, the field
$\ac{A(y)}$ is strong and $\ac{A(u,v)}$ has predimension zero over
it, by Proposition~\ref{rich} and its proof. Thus $\urk(u,v/Ay)<\omega$
by Lemma~\ref{upper} and invariance under algebraic base extension.
Writing $\oplus$ for the natural sum of ordinals, the Lascar
upper inequality gives
\[
 \omega\cdot2\leqslant\urk(u,v/A)
 \leqslant\urk(y/A)\oplus\urk(u,v/Ay).
\]
Since the natural sum of an ordinal below $\omega\cdot2$ and
a finite ordinal is still below $\omega\cdot2$, we obtain
$\urk(y/A)\geqslant\omega\cdot2$.
Since $\urk\leqslant\mrk$, this proves both equalities.
\end{proof}

\subsection{The arithmetic obstruction to collapse}\label{collapse}
The green subgroup $U$ in Theorem~\ref{main} is
torsion-free. We now consider a hypothetical bad field of
characteristic $p$ and allow torsion in the distinguished subgroup.
Passing to its connected component $T$, we obtain a pair $(K,T)$
of finite Morley rank with $T$ infinite, proper and connected.

For a set of primes $\pi$ and a positive integer $m$, we denote by
$m_\pi$ the largest divisor of $m$ all of whose prime factors belong
to $\pi$. We write $\pi^c$ for the complementary set of primes.

\begin{fact}[Hrushovski and Wagner {\cite[Theorem~4.1 and Corollary~4.3]{HW}}]\label{hwcount}
Let $(K,T)$ be as above. We denote by $\pi$ the set of prime orders
of elements of $T$ and put $\alpha=\mrk(T)/\mrk(K)$. Then
$0<\alpha<1$ and
\[
 |T\cap\mathbb F_{p^n}^\times|=(p^n-1)_\pi\asymp p^{\alpha n}.
\]
\end{fact}
Here $\asymp$ means that there are constants $c,C>0$, independent
of $n$, such that
\[
 c\,p^{\alpha n}\leqslant(p^n-1)_\pi\leqslant C\,p^{\alpha n}
 \qquad\text{for all }n\geqslant1.
\]
For $\mrk(T)=1$, the estimate for the number of points of $T$
over finite fields was obtained by Roche and Wagner \cite{RW}
(see \cite[p.~175]{HW}).

Following \cite[Definition~4.4]{HW}, we call a set of primes $\pi$
\emph{$p$-balanced} if $(p^n-1)_\pi\asymp p^{\alpha n}$ for some
$0<\alpha<1$. Thus the existence of a bad field of characteristic $p$
implies the existence of a $p$-balanced set of primes
(see \cite[Corollary~4.5]{HW}).

\begin{corollary}\label{collapseconsequences}
With the assumptions and notation of Fact~\ref{hwcount}, the
following hold.
\begin{enumerate}
\item\label{collapse:mersenne} \textup{(Wagner \cite{Wa})}
Only finitely many of the numbers $(p^n-1)/(p-1)$ are prime.
\item\label{collapse:torsion} Both $\pi$ and $\pi^c$ are infinite.
\item\label{collapse:largest} For $n\geqslant2$, we have
\[
 P^+(p^n-1)=O\bigl(p^{\max\{\alpha,1-\alpha\}n}\bigr),
\]
where $P^+$ denotes the largest prime factor.
\end{enumerate}
\end{corollary}
\begin{proof}
By Fact~\ref{hwcount} and the equality
$p^n-1=(p^n-1)_\pi(p^n-1)_{\pi^c}$, we have
\[
 (p^n-1)_\pi\asymp p^{\alpha n},\qquad
 (p^n-1)_{\pi^c}\asymp p^{(1-\alpha)n}.
\]

\emph{Item~(\ref{collapse:mersenne}).} We put $M_n=(p^n-1)/(p-1)$.
Since $p-1$ is fixed, both $(M_n)_\pi$ and $(M_n)_{\pi^c}$ tend
to infinity. Hence $M_n$ is composite for all sufficiently large $n$.

\emph{Item~(\ref{collapse:torsion}).} For every sufficiently large
prime $n>p$, the number $M_n$ therefore has a prime divisor in each
of $\pi$ and $\pi^c$. For any prime divisor $q$ of $M_n$, the
multiplicative order of $p$ modulo $q$ divides $n$. If it were $1$,
then $q$ would divide $p-1$ and $M_n\equiv n\pmod q$, whence
$q=n>p$, a contradiction. Thus the order is $n$, so distinct such
primes $n$ give distinct prime divisors in each of the two sets.

\emph{Item~(\ref{collapse:largest}).} Every prime divisor of $p^n-1$
divides one of the two factors in the above factorization, so the
assertion follows from the two estimates.
\end{proof}

For $p=2$, Item~(\ref{collapse:mersenne}) concerns the Mersenne primes,
whose infinitude is widely conjectured \cite{Po}.
By Item~(\ref{collapse:torsion}), no collapse of our construction can
preserve the torsion-freeness of the green subgroup. Even allowing
green elements of only finitely many prime orders would not suffice.
For $\mrk(K)=2$ and $\mrk(T)=1$, Item~(\ref{collapse:largest}) gives
$P^+(p^n-1)=O(p^{n/2})$. To exclude these ranks it would therefore
suffice to show that $P^+(p^n-1)/p^{n/2}$ is unbounded as $n$
ranges over the integers $n\geqslant2$.

As already observed by Wagner \cite[\S3.3]{W}, a green field of
finite Morley rank in positive characteristic cannot be obtained
as a generic model by amalgamation methods.
It would be interesting to identify precisely where the collapse
construction of Baudisch, Hils, Martin-Pizarro and Wagner \cite{BHMW}
breaks down in positive characteristic. In particular, one may ask whether
the obstruction can be detected directly in the model-theoretic construction,
independently of the arithmetic considerations above.

\section{Further applications and open problems}\label{future}

We first discuss a generalisation of
Ax's formal intersection theorem to arbitrary characteristic and
explain its relationship with Proposition~\ref{ax}. We then turn to
functional transcendence for Drinfeld modules and unlikely
intersections in positive characteristic. In particular, we announce
a solution to a conjecture of Masser. Finally, we discuss Bays's
conjecture and its relationship with the ultraproduct estimate of
Section~\ref{ultraproducts}.

We announce Theorems~\ref{generalax}, \ref{massercurve},
\ref{modcurve} and~\ref{defectfin} and Proposition~\ref{baysprop},
together with the inequality at the end of Subsection~\ref{bays}.
Their proofs will appear separately, although we include
the deduction of Theorems~\ref{massercurve} and~\ref{modcurve}
from Theorem~\ref{defectfin}.
None of these results is used in the proof of
Theorem~\ref{main}.

\subsection{Formal intersections}\label{formalintersections}
We announce a version of Ax's formal intersection theorem
\cite[Theorem~1F]{Ax72} in arbitrary characteristic.
The statement of \cite[Theorem~1F]{Ax72} contains no explicit
irreducibility assumption on the formal subvariety. Such an
assumption is essential, even in characteristic zero.

The following theorem gives an affirmative answer to
\cite[Question~1.4]{K} and the Main Conjecture of \cite[p.~695]{K24},
subject to the geometric integrality hypothesis of
\cite[Remark~1.8]{K}. In particular, it answers
\cite[Question~1.7]{K} without the quotient hypothesis. It also
implies the Specific Conjecture of \cite[p.~695]{K24}, in which
a formal isomorphism between the multiplicative group and an
ordinary elliptic curve is given over the base field.
The group $G$ need not be commutative.
As in \cite[Remark~1.8(1)]{K}, we use the ordinary tensor product.

\begin{theorem}\label{generalax}
Let $G$ be an algebraic group over a field $k$, $\mathcal A$ a closed
formal subgroup of $\widehat G$ and $\mathcal W\subseteq\mathcal A$
a closed formal subscheme at the identity. Suppose that
$\mathcal O_{\mathcal W}\otimes_k\ac k$ is a domain, and let $V$
be the Zariski closure of $\mathcal W$ in $G$. There is a closed formal
subgroup $\mathcal B$ of $\widehat G$ such that
\begin{equation*}\tag{1F}\label{onef}
 \mathcal A,\widehat V\subseteq\mathcal B,\qquad
 \dim\mathcal B\leqslant\dim\mathcal A+\dim V-\dim\mathcal W.
\end{equation*}
If $\mathcal A$ is smooth, we may take $\mathcal B$ smooth.
\end{theorem}

We explain how the multiplicative Ax--Schanuel inequality of
Section~\ref{multiplicative} fits into the general formal intersection
theorem.

\begin{fact}\label{formalimplication}
Theorem~\ref{generalax} implies Proposition~\ref{ax}.
\end{fact}
\begin{proof}[Sketch of proof]
We use the notation of Section~\ref{multiplicative}. We put
$V=\loc(x/k)$ and denote by $G$ the algebraic subgroup of $\Gm n$
generated by $V$. The integral multiplicative relations on $x$ give
$\dim G=\ell_k(x)$, since any monomial in $x$ with value in
$k^\times$ has value $1$.

Similarly, the $p$-adic multiplicative relations on $x$ define a formal
subgroup $\mathcal A$ of $\widehat G$ of dimension $\rho(x)$.
Indeed, the module of these relations is a direct summand of $\Zp^n$
of rank $n-\rho(x)$, since $1+\m_S$ is torsion-free. A change of
formal coordinates therefore reduces the relations to coordinate
equations.

The formal locus $\mathcal W$ of $x$ is contained in $\mathcal A$,
has dimension $\andeg_k(x)$ and has Zariski closure $V$.
By \cite[Proposition~4.5]{K}, the formal subgroup $\mathcal B$
obtained from Theorem~\ref{generalax} is $\widehat G$, since it
contains $\widehat V$ and $V$ generates $G$. Hence \eqref{onef} gives
\[
 \ell_k(x)\leqslant\td(x/k)+\rho(x)-\andeg_k(x),
\]
as required.
\end{proof}

\subsection{Drinfeld modules}\label{drinfeld}

In \cite[\S6.2]{K12}, I pointed out a possible connection between
positive characteristic Ax--Schanuel inequalities for additive power
series and transcendence theory for Drinfeld modules, in particular
for the Carlitz exponential. I returned to this question in
\cite[pp.~695--696]{K24}. One difficulty was that the coefficients
of the exponential involve an element $\theta$ transcendental over
$\mathbb F_q$, whereas the results of \cite{K12} concern additive
power series with coefficients in a finite field.

Here we include $\theta$ in the coefficient field and use independent
formal variables for the arguments. Interestingly, the dependence of
the coefficients on $\theta$ plays an essential role in Todorov's proof
of the Carlitz case (see \cite[Proposition~6.1]{TodAx}).

We fix $q=p^a$, an algebraically closed field $C$ of characteristic $p$
and $\theta\in C$ transcendental over $\mathbb F_q$. We put
$K=\mathbb F_q(\theta)$. Let $R$ be a complete Noetherian local
$C$-domain with residue field $C$ and maximal ideal $\m_R$. For
$z=(z_1,\ldots,z_n)\in\m_R^n$ we put
\[
 d(z)=\dim C[[z_1,\ldots,z_n]],
\]
where the ring on the right is the image of $C[[X_1,\ldots,X_n]]$
in $R$ under $X_j\mapsto z_j$. We apply one-variable series
coordinatewise to tuples.

\subsubsection{The Carlitz exponential}\label{carlitz}

We write
\[
 e_0(X)=\exp_C(X)=\sum_{m\geqslant0}c_m X^{q^m},\qquad
 c_0=1,\qquad c_m=\frac{c_{m-1}^q}{\theta^{q^m}-\theta}
 \quad(m>0).
\]
For $f\in K$ we define the \emph{Hasse derivatives}
$\partial_\theta^{(i)}f$ by the expansion
\[
 f(\theta+U)=\sum_{i\geqslant0}(\partial_\theta^{(i)}f)U^i.
\]
We put
$e_i(X)=\sum_{m\geqslant0}(\partial_\theta^{(i)}c_m)X^{q^m}$.
We differentiate the coefficients before substituting the arguments.
In particular, we need no extension of the Hasse derivatives to $C$
or to $R$.

An earlier functional result concerns linear arguments $\alpha_j X$.
Denis \cite[p.~76]{Den} recalls the algebraic independence of the
functions $e_i(\alpha_j X)$ for $0\leqslant i<p$ and $K$-linearly
independent $\alpha_j$ in an algebraic closure of the completion of $K$
at infinity. He attributes the case $i=0$ to Yu. In this range the
ordinary coefficient derivatives used by Denis differ from the Hasse
derivatives by the nonzero factors $i!$.

Todorov \cite[Theorem~2]{TodAx} has recently proved an
Ax--Schanuel theorem for Carlitz exponentials of several ranks,
including their coefficient hyperderivatives of arbitrary orders.
We state the special case concerning the Carlitz exponential above.

The case $r=0$ was also obtained independently by Baker
\cite[Theorem~3.1]{Bak}.

I had independently obtained Theorem~\ref{carlitzas} below by a related argument
using additive power series and the poles of the coefficients $c_m$
at finite primes of $K$.

\begin{theorem}[Todorov {\cite[Theorem~2]{TodAx}}]
\label{carlitzas}
If $z_1,\ldots,z_n\in\m_R$ are linearly independent over $K$, then
for every integer $r\geqslant0$ we have
\[
 \td\bigl(z,e_0(z),\ldots,e_r(z)/C\bigr)
 \geqslant (r+1)n+d(z).
\]
\end{theorem}

The field of linear independence already matters for $r=0$, since
$e_0(\theta X)=\theta e_0(X)+e_0(X)^q$.

We indicate how Theorem~\ref{carlitzas} follows from
Theorem~\ref{generalax} and Todorov's arithmetic rank condition.

\begin{proof}[Sketch of an alternative proof]
Put $x=(z,e_0(z),\ldots,e_r(z))$ and let $\Gamma$ be the formal
graph of $(e_0,\ldots,e_r)$ acting coordinatewise. Let $H$ be the
algebraic subgroup of $\mathbb G_a^{(r+2)n}$ generated by
$\loc(x/C)$. The formal locus of $x$ has dimension $d(z)$.
Applying \eqref{onef} in $H$, as in
Fact~\ref{formalimplication}, we obtain
\[
 \td(x/C)\geqslant d(z)+\dim H-\dim(\Gamma\cap\widehat H).
\]

Put $b=(r+2)n-\dim H$ and use the conventions concerning $\tau$
introduced before Proposition~\ref{drinfeldred}.
Choose $\dim H$ algebraically independent coordinate functions $Y$
on $H$. For each remaining coordinate $T$, choose a nonzero
polynomial relation $P(Y,T)$ on $H$ of least total degree.
Then $P(U+V)-P(U)-P(V)$ vanishes on $H\times H$ and has smaller
degree in each block of variables, so it is identically zero
by minimality. Thus $P$ is additive. Since each relation involves
its own coordinate $T$, the resulting matrix over $C[\tau]$
has a diagonal $b\times b$ submatrix with nonzero diagonal.
On restriction to $\Gamma$, this matrix still has row rank $b$
over $C((\tau))$. Indeed, by
\cite[Definition~3.1 and Proposition~6.1]{TodAx},
a drop in rank would force its left row space to contain a nonzero
element of $K^n$. Clearing negative powers of $\tau$ and evaluating
at $z$, we would obtain a vanishing Frobenius power of a nontrivial
$K$-linear combination of the $z_j$, a contradiction.

Gaussian elimination and clearing negative powers of $\tau$ now
express a $p$-power of each pivot coordinate as a series in the
$n-b$ free coordinates. Hence
$\dim(\Gamma\cap\widehat H)\leqslant n-b$, which gives the result.
\end{proof}

\begin{corollary}\label{carlitzalg}
Suppose that $z_1,\ldots,z_n\in XC[[X]]$ are algebraic over $C(X)$
and linearly independent over $K$. Then the series
\[
 e_i(z_j),\qquad i\geqslant0,\quad 1\leqslant j\leqslant n,
\]
are algebraically independent over $C(X)$.
\end{corollary}
\begin{proof}
We have $d(z)=1$, since $C[[X]]$ is finite over $C[[z_1]]$.
Moreover, $\td(X,z/C)=1$. For each $r$, Theorem~\ref{carlitzas}
therefore gives $(r+1)n$ algebraically independent series over
$C(X,z)$, namely the $e_i(z_j)$ with $i\leqslant r$.
\end{proof}

Theorem~\ref{carlitzas} is a functional analogue of Denis's
Schanuel conjecture \cite[p.~76]{Den}, including its strengthening
involving coefficient derivatives. For arithmetic results concerning
values of the Carlitz exponential and its coefficient
hyperderivatives, see \cite[Theorem~5]{Tod} and the recent preprint
\cite[Corollary~2]{TodUnified}.

It would be interesting to apply Theorem~\ref{carlitzas} to the
unlikely intersection conjecture of Brownawell and Masser
\cite[\S1]{BM} for curves in products of Carlitz modules.
See also \cite[pp.~5--6]{BNS} and \cite[\S8]{TodAx}.

\subsubsection{Higher rank}\label{higherrank}

We consider a Drinfeld $\mathbb F_q[T]$-module $\phi$ over $C$ of
generic characteristic, given by
\[
 \phi_T(X)=\theta X+\sum_{i=1}^s g_i X^{q^i},\qquad g_s\ne0.
\]
We write $e_\phi=\exp_\phi$ for its \emph{normalized formal exponential}.
Thus $e_\phi'(0)=1$ and $e_\phi(\theta X)=\phi_T(e_\phi(X))$.
We denote by $K_\phi$ the fraction field of the ring of linear
coefficients of endomorphisms of $\phi$ over $C$.

The Schanuel-type conjecture in \cite[Conjecture~3.5.7]{BP} concerns
values of Drinfeld exponentials and quasi-periodic functions.
For a module defined over $\ac K$, Chang and Papanikolas
\cite[Theorem~1.1.1]{CP} proved that logarithms of algebraic points
which are linearly independent over the endomorphism field are
algebraically independent over $\ac K$. On the functional side,
Binyamini, Novikov and Saettone \cite[Theorem~3.1]{BNS} give an
Ax--Lindemann theorem for the product of two Drinfeld modules of
equal rank.

We consider the following question about arbitrary formal germs,
involving only the exponential.

\begin{question}\label{drinfeldquestion}
If $z_1,\ldots,z_n\in\m_R$ are linearly independent over $K_\phi$,
do we have
\[
 \td(z,e_\phi(z)/C)\geqslant n+d(z)\,?
\]
\end{question}

For Drinfeld modules defined over $\ac K$, an affirmative answer
is given in a recent preprint of Todorov
\cite[Corollary~4]{TodUnified}, as a consequence of a more general
result involving several Drinfeld modules and their quasi-periodic
functions. In Question~\ref{drinfeldquestion} we allow the
coefficients $g_1,\ldots,g_s$ to be arbitrary elements of $C$.

In rank one, Theorem~\ref{carlitzas} with $r=0$ gives an affirmative
answer for every $n$. Indeed, choosing $c\in C^\times$ with
$c^{q-1}=g_1$, we have $e_\phi(X)=c^{-1}e_0(cX)$. Since
$K\subseteq K_\phi$ and $d(cz)=d(z)$, we may apply the theorem
to $cz$.

In higher rank, independence over $K$ alone would be insufficient.
For example, if $\phi_T(X)=\theta X+X^{q^s}$ with $s>1$, then
$e_\phi(\alpha X)=\alpha e_\phi(X)$ for $\alpha\in\mathbb F_{q^s}$.
We may therefore take $X,\alpha X$ with
$\alpha\in\mathbb F_{q^s}\setminus\mathbb F_q$.

For a single argument there is a short direct proof in every rank.

\begin{proposition}\label{drinfeldone}
Question~\ref{drinfeldquestion} has an affirmative answer for $n=1$
in every rank.
\end{proposition}
\begin{proof}
We put $f=e_\phi(X)$ and suppose that $E=C(X,f)$ is finite over
$C(X)$. Substitution of $\theta X$ for $X$ induces a $C$-embedding
$\sigma\colon E\to E$, since $\sigma(f)=\phi_T(f)$. It maps $C(X)$
onto itself, so $[\sigma(E):C(X)]=[E:C(X)]$ and hence $\sigma(E)=E$.
As $f$ is nonconstant, $[E:C(f)]$ is finite. We obtain
\[
 [E:C(f)]=[E:C(\phi_T(f))]=q^s[E:C(f)],
\]
a contradiction. For $0\ne z\in\m_R$, substitution $X\mapsto z$ is
injective on $C[[X]]$, since every nonzero series is a power of $X$
times a unit. Thus $\td(z,e_\phi(z)/C)=2=1+d(z)$.
\end{proof}

We conclude this subsection by showing that the rank condition
used by Todorov \cite[Definition~3.1 and Proposition~3.2]{TodAx}
is also necessary in our setting.

We identify additive series with series in $\tau$, where
$\tau(X)=X^p$ and $\tau c=c^p\tau$. Multiplication corresponds to
composition. We take all row ranks and left row spaces below over
the skew field of Laurent series $\mathcal E=C((\tau))$.
For a matrix $B$, we write $B e_\phi$ for the matrix obtained by
multiplying each entry of $B$ on the right by $e_\phi$.

\begin{proposition}\label{drinfeldred}
For fixed $\phi$ and $n$, an affirmative answer to
Question~\ref{drinfeldquestion} for all $R$ is equivalent to the
following assertion. For all $b\geqslant1$ and
$A,B\in C[\tau]^{b\times n}$ such that
\[
 \rk[\,A\ B\,]=b,\qquad \rk(A+B e_\phi)<b,
\]
the left row space of $A+B e_\phi$ contains a nonzero vector in
$K_\phi^n$.
\end{proposition}

\begin{proof}
Sufficiency follows from \cite[Proposition~3.2]{TodAx}, applied
to the formal germ $C[[z_1,\ldots,z_n]]$, the diagonal matrix
$e_\phi I_n$ and the set of nonzero rows in $K_\phi^n$.

Conversely, suppose that the matrix assertion fails. Put
\[
 M=A+B e_\phi,\qquad u=\rk M<b.
\]
Choose a matrix $N$ whose columns form a basis of the right
kernel of $M$, taking the $n-u$ free coordinates to form the
identity matrix. Multiplying $N$ on the right by $\tau^h I_{n-u}$
for some $h\geqslant0$, we may assume that its entries belong
to $C[[\tau]]$. Its columns still form a basis of the right
kernel of $M$.

Put $R=C[[X_1,\ldots,X_{n-u}]]$ and let
\[
 z=N(X_1,\ldots,X_{n-u})^{\mathrm t},
\]
where the entries of $N$ act as additive power series.
The free coordinates of $z$ are $X_1^{p^h},\ldots,X_{n-u}^{p^h}$,
so $d(z)=n-u$.

If $c\in K_\phi^n$ is a row such that $cz=0$, then $cN=0$,
as we see by setting all but one of the variables equal to zero
in turn. Thus $c$ belongs to the left row space of $M$, whence
$c=0$ by our assumption. The coordinates of $z$ are therefore
linearly independent over $K_\phi$.

On the other hand, $MN=0$ gives
\[
 Az+B e_\phi(z)=0.
\]
Since $[\,A\ B\,]$ has row rank $b$, row reduction over the
skew field of fractions of $C[\tau]$ and clearing left
denominators give a nonzero additive polynomial in each pivot
coordinate of $(z,e_\phi(z))$ equal to an additive polynomial
in the remaining $2n-b$ coordinates. Hence
\[
 \td(z,e_\phi(z)/C)\leqslant 2n-b
 <2n-u=n+d(z),
\]
contrary to the inequality in Question~\ref{drinfeldquestion}.
\end{proof}

The Drinfeld modular $j$-function, for which Binyamini, Novikov
and Saettone \cite{BNSj} give an Ax--Schanuel theorem in odd
characteristic, is a different function from both $e_\phi$ and
the elliptic $j$-invariant below.

\subsection{Unlikely intersections}\label{unlikely}

We put $k=\F$ and fix an algebraically closed field $L$ containing $k$.
All varieties in this subsection are defined over $L$. We take generic
points over $L$ in a larger algebraically closed field. The distinction
between $k$ and $L$ is essential. For example, on a curve any two
rational functions are algebraically dependent over $L$, but they may
be algebraically independent over $k$.

We write $Y(1)$ for the classical modular curve parametrizing elliptic
curves by their $j$-invariants. For an algebraically closed field $B$
containing $k$ and a tuple $j$ of such invariants, we denote by $s_B(j)$
the number of geometric isogeny classes represented by entries outside
$B$. Isogenous elliptic curves have interalgebraic invariants over $k$,
so an isogeny class cannot meet both $B$ and its complement.

\subsubsection{Masser's conjecture}\label{massersub}
Over $k$ every nonzero element has finite multiplicative order. For
example, on the curve $x_1+x_2=1$ no nontrivial monomial is constant,
but every $k$-point satisfies two independent multiplicative relations.
Masser proposed a hypothesis on \emph{pairs} of monomials to deal
with this difficulty. He proved his conjecture for $n=3$ and for
certain lines in arbitrary dimension (see also
\cite[Theorem~B]{BMadd}). The following theorem answers Masser's
conjecture \cite[p.~506]{M} for curves in algebraic tori of arbitrary
dimension.

\begin{theorem}\label{massercurve}
Let $X\subseteq\Gm n$ be an irreducible curve, $n\geqslant2$, with
generic point $x$. Suppose that $x^u,x^v$ are algebraically independent
over $k$ whenever $u,v\in\Z^n$ are linearly independent.
Then there are only finitely many $b\in X(L)$ for which
\[
 b^u=b^v=1
\]
for some linearly independent $u,v\in\Z^n$, which may depend on $b$.
\end{theorem}

The condition on $b$ is equivalent to $\ell_k(b)\leqslant n-2$.
Indeed, if two independent monomials take values in $k^\times$, we
can raise each of them to a positive integral power to obtain value $1$.

\subsubsection{A modular analogue of Masser's conjecture}\label{modularcurve}
In characteristic zero, the function field result of Pila and Scanlon
\cite[Corollary~1.1]{PS} gives, for a Hodge generic curve in $Y(1)^n$
over an extension of $\mathbb C$, finiteness of its nonconstant points
lying on special subvarieties of codimension at least two. In our
setting, we count isogeny classes outside $k$. The counterpart of
Masser's hypothesis concerns pairs of coordinates.

\begin{theorem}\label{modcurve}
Let $X\subseteq Y(1)^n$ be an irreducible curve, $n\geqslant2$, with
generic point $j=(j_1,\ldots,j_n)$. Suppose that $j_i,j_l$ are
algebraically independent over $k$ whenever $i\ne l$.
Then there are only finitely many $b\in X(L)$ satisfying
\[
 s_k(b)\leqslant n-2.
\]
\end{theorem}

Under the stronger hypothesis that \emph{all} the coordinates of
the generic point are algebraically independent over $k$, both
finiteness assertions follow from Chatzidakis, Ghioca, Masser and
Maurin \cite[Theorem~1.2]{CGMM}. Indeed, the affine closure of $X$
then lies in no proper $k$-subvariety of $\mathbb A^n$, whereas each
exceptional point $b$ lies in a $k$-subvariety of codimension at
least two, since $\td(b/k)\leqslant\ell_k(b)$ in the toric case and
$\td(b/k)\leqslant s_k(b)$ in the modular case. Its intersection
with the curve is finite, so $b$ is algebraic over a fixed finitely
generated field of definition of the curve over $k$.

Pairwise independence allows more curves. For example, if $c\in L$ is
transcendental over $k$ and $t$ is transcendental over $L$, then the
tuple $(c,t,c+t)$ satisfies the hypothesis of Theorem~\ref{modcurve}
and has transcendence degree two over $k$.

\subsubsection{A positive characteristic version of Zilber--Pink for products}\label{products}
Theorems~\ref{massercurve} and~\ref{modcurve} are consequences of a
common higher-dimensional result for products of tori and modular
curves. The example in Section~\ref{intro} shows why the usual
notion of defect has to be modified.

In characteristic zero, Habegger and Pila
\cite[Definition~2.5, Conjecture~2.6 and Lemma~2.7]{HP}
formulated Zilber--Pink in terms of optimal subvarieties. The \emph{defect}
of $Y$ is the difference between the dimension of the smallest
special subvariety containing $Y$ and $\dim Y$. A subvariety is
\emph{optimal in $X$} if its defect is strictly smaller than that of every
strictly larger subvariety of $X$. For a product of a torus and
modular curves, Fowler \cite[Conjecture~6.1 and Proposition~6.4]{Fow}
considered powers of the graph of a rational function of $j$ and
proved the case of a single graph. We retain the comparison with
larger subvarieties and modify the defect.

Let $Y\subseteq\Gm n\times Y(1)^m$ be irreducible of dimension $s$,
with generic point $v=(x,j)$. Either factor may be absent. We consider
all maps
\[
 P(v)=([M]x,j_I),
\]
where $M$ is an integer matrix with $n$ columns and $I$ is a subset of
$\{1,\ldots,m\}$. Either list of coordinates may be empty. We put
\[
 t_P=\td(P(v)/k),\qquad B_P=\ac{k(P(v))}
\]
in the algebraically closed field containing $v$.

\begin{definition}\label{dhdef}
For an integer $h$ with $0\leqslant h\leqslant s$ we put
\[
 D_h(Y)=\min_{P:\,t_P\leqslant s-h}
 \bigl(t_P+\ell_{B_P}(x)+s_{B_P}(j)-s\bigr).
\]
We call $Y$ \emph{$D_h$-optimal in $X$} if $Y\subseteq X$ and
$D_h(Y)<D_h(Z)$ for every irreducible $Z$ with
$Y\subsetneq Z\subseteq X$.
\end{definition}

For $h=s$ we recover $\ell_k(x)+s_k(j)-s$, since then $B_P=k$.
In particular, at a point $b=(x,j)$ we have
$D_0(b)=\ell_k(x)+s_k(j)$. For $h=0$ and $Y$ defined over $k$,
taking $P$ to be the identity gives $D_0(Y)=0$, since for every $P$
\[
 t_P+\ell_{B_P}(x)+s_{B_P}(j)
 \geqslant t_P+\td(v/B_P)=\td(v/k)\geqslant s.
\]
In the example of Section~\ref{intro}, the ordinary defects of the
surface $V$ and the curves $X_q$ are $4-2=2$ and $2-1=1$, respectively.
Thus each $X_q$ is optimal in $V$ for the ordinary defect. Since
$D_0(V)=D_0(X_q)=0$, none of these curves is $D_0$-optimal in $V$.

\begin{theorem}\label{defectfin}
For every integer $h\geqslant0$ and every subvariety
$X\subseteq\Gm n\times Y(1)^m$ there are only finitely many
irreducible subvarieties of $X$ of dimension at least $h$ which
are $D_h$-optimal in $X$.
\end{theorem}

\begin{proof}[Deduction of Theorems~\ref{massercurve} and \ref{modcurve}]
In the toric case, for $t_P\leqslant1$ the group
$\{u\in\Z^n:x^u\in B_P^\times\}$ has rank at most $t_P$.
Indeed, no nontrivial monomial has value in $k^\times$ and two
independent monomials cannot both have values in a field of
transcendence degree one over $k$. Thus $\ell_{B_P}(x)\geqslant n-t_P$.
In the modular case at most $t_P$ coordinates can belong to $B_P$
and the generic coordinates are pairwise nonisogenous, so
$s_{B_P}(j)\geqslant n-t_P$. In both cases the empty projection gives
$D_0(X)=n-1$. Each exceptional point $b$ has $D_0(b)\leqslant n-2$.
As $X$ is an irreducible curve, $b$ is $D_0$-optimal in $X$, and
Theorem~\ref{defectfin} applies.
\end{proof}

In proving Theorem~\ref{defectfin} we apply the descent through
Frobenius powers described in Remark~\ref{additive}(\ref{additive:descent})
to the groups
$\varprojlim_a F^\times/(F^\times)^{p^a}$ associated with fields $F$
of characteristic $p$. For the modular coordinates we also use
Voloch's method \cite{V} to establish independence of the Kummer
classes attached to pairwise nonisogenous ordinary elliptic curves
with nonconstant $j$-invariants.

\subsection{Bays's weak CIT in positive characteristic}\label{bays}

Theorem~\ref{defectfin} gives a finiteness statement for a modified
notion of defect. It leaves open Bays's conjecture, which concerns
ordinary atypical intersections. We announce an equivalence, in all
ambient dimensions taken together, between the weak and arithmetic
versions of this conjecture and an ultraproduct formulation closely
related to Proposition~\ref{transfer}. We also announce the arithmetic
version in ambient dimensions at most three.

We recall Bays's weak $\mathrm{CIT}_p$
\cite[Definition~2.1 and Conjecture~5.2]{Bays}.
We use $\mathbb N=\{0,1,\ldots\}$.

\begin{baysconjecture}[Bays]\phantomsection\label{baysconj}
Let $K\models\mathrm{ACF}_p$ and let $W\subseteq\Gm n$ be an algebraic
subvariety defined over $K$. There are finitely many polynomial vectors
\[
 F_j\in\Z[X_1,\ldots,X_{s_j}]^n,\qquad j=1,\ldots,l,
\]
with the following property. Let $T\subseteq\Gm n$ be a subtorus,
$c\in\Gm n(K)$ and $S$ an irreducible component of $W\cap cT$ such that
\[
 \dim S>\dim W+\dim T-n.
\]
Then for some $j\in\{1,\ldots,l\}$ and $t_1,\ldots,t_{s_j}\in\mathbb N$
we have
\[
 m:=F_j(p^{t_1},\ldots,p^{t_{s_j}})\ne0
 \qquad\text{and}\qquad x^m\ \text{is constant on }S.
\]
\end{baysconjecture}

We call a component $S$ satisfying the strict dimension inequality
\emph{atypical}. The list of polynomial
vectors depends only on $W$, whereas the exponents and the constant may depend on $S$. In the example of Section~\ref{intro},
the single vector $F(X)=(-X,0,1,0)$ accounts for all the curves $X_q$,
since $x_3/x_1^q=1$ on $X_q$.

In \cite{Bays} the exponents $t_i$ may be negative. The two
formulations are equivalent since, after homogenising each $F_j$,
we can clear all denominators by a common power of $p$.

In the arithmetic version of Bays's conjecture
\cite[Conjecture~5.3]{Bays}, the translating point $c$ in
the \hyperref[baysconj]{weak version} is required to be torsion and the
conclusion is strengthened to $x^m=1$ on the atypical component.
Bays \cite[p.~9]{Bays} observes that his Conjecture~5.3 is
equivalent to his original formulation of $\mathrm{CIT}_p$
\cite[Conjecture~2.1]{Bays} and indicates how the latter implies
his weak $\mathrm{CIT}_p$ \cite[Conjecture~5.2]{Bays}.
In a forthcoming paper, we shall give a direct proof of the
equivalence of the weak and arithmetic versions.

For the ultraproduct formulation of Bays's conjecture, we fix a
nonprincipal ultrafilter $\ult$ on $\mathbb N$. In the
ultrapower $\,{}^*\Z$ we consider the subring
\[
 R:=\Z[p^N:N\in{}^*\mathbb N].
\]
Every $m\in R^n$ can be written as $F(p^{N_1},\ldots,p^{N_s})$
for a single standard polynomial vector $F\in\Z[X_1,\ldots,X_s]^n$
and possibly nonstandard natural numbers $N_1,\ldots,N_s$.

Let $k_i$ be algebraically closed fields of characteristic $p$ and let
$x_i$ be $n$-tuples of nonzero elements in field extensions of $k_i$.
We put
\[
 k:=\prod_{\ult} k_i,\qquad L:=\prod_{\ult} k_i(x_i),\qquad x:=[x_i]_{\ult}.
\]
For $m=[m_i]_{\ult}\in R^n$ we define $x^m:=[x_i^{m_i}]_{\ult}\in L^\times$.
We denote by $d,r$ the unique nonnegative integers such that for
$\ult$-almost all $i$ we have
\[
 \td(x_i/k_i)=d,\qquad \ell_{k_i}(x_i)=r.
\]

\begin{proposition}\label{baysann}\label{baysprop}
In all ambient dimensions taken together, the following conditions
are equivalent.
\begin{enumerate}
\item Bays's weak $\mathrm{CIT}_p$.
\item The arithmetic version of Bays's conjecture.
\item For every $n$ and every family of fields and tuples as above,
we have
\begin{equation}\label{baysbound}
 \bigl(x^m\notin k^\times\text{ for every }0\ne m\in R^n\bigr)
 \quad\Longrightarrow\quad \td(x/k)\geqslant n-r+d.
\end{equation}
\end{enumerate}
Moreover, the arithmetic version of Bays's conjecture holds for
$n\leqslant3$.
\end{proposition}

For comparison with \eqref{baysbound}, we also announce the following
consequence of \eqref{as}, obtained by the method of
Proposition~\ref{transfer}. For the perfect core
$C:=\bigcap_{j\geqslant0}L^{p^j}$, we have
\[
 \td(x/C)\geqslant d+\ell_C(x)-r.
\]
A monomial in $x$ may lie in $C^\times$ without lying in $k^\times$.
For example, if $z_i$ is transcendental over $k_i$ and $x_i=(z_i,z_i^{p^i})$,
then $[z_i^{p^i}]_{\ult}\in C\setminus k$. Here the row $(-p^{[i]_{\ult}},1)$
recovers a relation over $k$. In general, when $\td(x/k)<n-r+d$,
we do not know how to pass from a drop in rank over $C$ to such a
relation over $k$ with exponents in $R$.

\end{document}